\documentclass[11pt]{article}
\usepackage[margin=1in]{geometry}
\usepackage{amsmath,amssymb,amsthm}
\usepackage{mathtools}
\usepackage{enumitem}
\usepackage{booktabs}
\usepackage[mathcal,mathscr]{eucal}
\usepackage{xcolor}
\usepackage{dsfont}
\usepackage{hyperref}
\hypersetup{
	colorlinks=true,
	linkcolor=blue,
	citecolor=red,
	filecolor=magenta,
	urlcolor=cyan,
	linktocpage=true
}
\usepackage{titling}
 \usepackage{algorithm,algpseudocode,graphicx}
\algrenewcommand\algorithmicrequire{\textbf{Input:}}
\algrenewcommand\algorithmicensure{\textbf{Output:}}
\usepackage{tikz}
\usetikzlibrary{patterns,decorations.pathreplacing,calc}

\newtheorem{theorem}{Theorem}[section]
\newtheorem{lemma}[theorem]{Lemma}
\newtheorem{corollary}[theorem]{Corollary}
\newtheorem{proposition}[theorem]{Proposition}
\newtheorem{claim}[theorem]{Claim}

\newcommand*{\claimproofname}{Proof of claim.}
\newenvironment{claimproof}[1][\claimproofname]{\begin{proof}[#1]}{\end{proof}}

\theoremstyle{definition}
\newtheorem{definition}[theorem]{Definition}
\newtheorem{problem}[theorem]{Problem}
\newtheorem{remark}[theorem]{Remark}

\newcommand{\I}{\mathcal{I}}
\newcommand{\rk}{r}
\newcommand{\dd}{d}
\newcommand{\ii}{i}

\newcommand{\K}{\mathcal{K}}
\newcommand{\C}{\mathcal{C}}

\let\oldchi\chi
\DeclareRobustCommand{\raisedchi}{{\mathpalette\irchi\relax}}
\newcommand{\irchi}[2]{\raisebox{\depth}{$#1\oldchi$}}
\let\chi\raisedchi

\newcommand{\free}{\operatorname{free}}
\newcommand\Mf{M^{\free}}
\newcommand{\lk}{\operatorname{lk}}

\newcommand{\blfootnote}[1]{%
  \begingroup
  \renewcommand{\thefootnote}{}%
  \footnotetext{#1}%
  \endgroup
}

\newlength{\bibitemsep}
\newlength{\bibparskip}
\let\oldthebibliography\thebibliography
\renewcommand\thebibliography[1]{%
  \oldthebibliography{#1}%
  \setlength{\parskip}{\bibitemsep}%
  \setlength{\itemsep}{\bibparskip}%
}

\title{Coherent Colorings of Matroids}

\thanksmarkseries{alph}
\author{
Kristóf Bérczi\thanks{MTA-ELTE Matroid Optimization Research Group and HUN-REN–ELTE Egerváry Research Group, Department of Operations Research, ELTE Eötvös Loránd University, and HUN-REN Alfréd Rényi Institute of Mathematics, Budapest, Hungary. Email: \texttt{kristof.berczi@ttk.elte.hu}.}
\and
Karthekeyan Chandrasekaran\thanks{Grainger College of Engineering, University of Illinois, Urbana-Champaign. Email: \texttt{karthe@illinois.edu}.}
\and
Tamás Király\thanks{HUN-REN-ELTE Egerv\'ary Research Group, Department of Operations Research, E\"otv\"os Loránd University, Budapest, Hungary. Email: \texttt{tamas.kiraly@ttk.elte.hu}.}
\and
Daniel P. Szabo\thanks{Intelligent Combinatorial Structures Research Lab, Pannon University, Veszprém, and Department of Operations Research, E\"otv\"os Loránd University, Budapest, Hungary. Email: \texttt{dszabo2@wisc.edu}.}
}
\date{}

\begin{document}
\maketitle

\begin{abstract}
If two matroids on a common ground set can each be covered by $k$ independent sets, then $2k-1$ common independent sets always suffice to cover the ground set, and a conjecture of Aharoni, Berger and Ziv asserts that even $k+1$ are sufficient. We study a version of the problem where the two matroids are related: both arise from a single matroid by making a subset of the elements co-loops. This can be formulated as the following coloring problem: given a matroid $M$ on $E$ and $X,Y\subseteq E$, a \emph{coherent coloring} is a partition of $E$ into sets $F$ such that both $F\setminus X$ and $F\setminus Y$ are independent in $M$. Assuming that $E\setminus X$ and $E\setminus Y$ can both be partitioned into $k$ independent sets, we show that a coherent coloring with $\lceil 3k/2\rceil$ colors exists and can be found in polynomial time, and that $\lceil 4k/3\rceil$ colors always suffice. In particular, the conjectured bound $k+1$ holds in this setting for $k\le 3$. On the other hand, already for graphic matroids, deciding whether two colors suffice when $k=2$ is NP-complete. We complement this by showing that two colors suffice for graphic matroids when $X$ and $Y$ are single edges and $k=2$, along with a binary example showing that this fails in general.
\medskip


\end{abstract}

\blfootnote{\mbox{}}
\blfootnote{
\textbf{Use of generative AI.} The proofs of the upper bounds in Theorems~\ref{thm:threehalves} and~\ref{thm:fourthirds} were obtained with the assistance of ChatGPT-5.6 Sol. The authors subsequently verified the arguments and revised their presentation. Claude Opus 5.5 was used to improve the presentation. 
Authors take full responsibility for their correctness. }

\newpage
\tableofcontents

\newpage
\section{Introduction}

Partitioning the ground set of a matroid into as few independent sets as possible is one of the classical problems of matroid theory. By Edmonds' matroid partition theorem~\cite{edmonds1965minimum,edmonds1968partition}, a matroid $M$ on $E$ with rank function $r$ can be covered by $k$ independent sets if and only if $|S|\le k\cdot\rk(S)$ for every $S\subseteq E$, and a minimum cover can be found in polynomial time. In particular, the covering or coloring number $\chi(M)$ is $\max\{\lceil|S|/\rk(S)\rceil\colon S\subseteq E,\, r(S)>0\}$; for graphic matroids this is the arboricity formula of Nash-Williams~\cite{nashwilliams1964decomposition}.

For two matroids the picture is much less complete. Given matroids $M_1$ and $M_2$ on the same ground set $E$, let $\chi(M_1\cap M_2)$ denote the least number of common independent sets covering $E$. Clearly $\chi(M_1\cap M_2)\ge\max\{\chi(M_1),\chi(M_2)\}$, and equality holds when both matroids are partition matroids: this is K\H{o}nig's edge-coloring theorem for bipartite graphs~\cite{konig1916graphen}. This holds more generally for any two strongly base orderable matroids by a result of Davies and McDiarmid \cite{davies1976disjoint}. However, equality fails in general. For example, color the edges of $K_4$ so that opposite edges get the same color, and let $M_1=M(K_4)$ and $M_2$ the partition matroid whose classes are the color classes. Both are $2$-colorable, but the common bases are the rainbow spanning trees, which are exactly the four stars, and the complement of a star is a triangle; so $\chi(M_1\cap M_2)=3$. Aharoni, Berger and Ziv~\cite{aharoni2012edge} conjectured that this is the worst that can happen, that is, $\chi(M_1\cap M_2)\le\max\{\chi(M_1),\chi(M_2)\}+1$. The best known general bound is $2\max\{\chi(M_1),\chi(M_2)\}-1$, due to Berger and Guo~\cite{berger2024coloring}, improving the bound $2\max\{\chi(M_1),\chi(M_2)\}$ of Aharoni and Berger~\cite{aharoni2006intersection}. Both proofs are topological, and a polynomial-time algorithm achieving $2\max\{\chi(M_1),\chi(M_2)\}$ was only found recently by Arndt, Moseley, Pruhs, Swamy, and Zlatin~\cite{arndt2026approximation}.

Several well-known conjectures are special cases of covering by common independent sets or of packing common bases. Rota's basis conjecture~\cite{huang1994relations} states that if the ground set of a rank-$n$ matroid $M_1$ can be partitioned into disjoint bases $B_1,\dots,B_n$, then $B_1\cup\dots\cup B_n$ can be partitioned into $n$ transversal bases, i.e.\ bases meeting every $B_i$ in exactly one element. Equivalently, if $M_2$ is the partition matroid with classes $B_1,\dots,B_n$, then $\chi(M_1\cap M_2)=n$. 
After the work of Buci\'c, Kwan, Pokrovskiy and Sudakov~\cite{bucic2020halfway} and Pokrovskiy~\cite{pokrovskiy2020rota}, Montgomery and Sauermann~\cite{montgomery2025asymptotically} recently showed that $(1-o(1))n$ disjoint transversal bases exist and that $(1+o(1))n$ transversal bases suffice to cover; the algorithm of~\cite{arndt2026approximation} makes a version of the latter constructive. Woodall's conjecture~\cite{woodall1978menger}, that a digraph in which every directed cut has at least $k$ edges contains $k$ disjoint dijoins, can likewise be formulated as packing common bases of two matroids, one of which is a partition matroid \cite{frank1984matroids}.

In all of these examples the two matroids are of a very different nature: typically one of them is a partition matroid encoding the colors, and the other carries the structure. At the other extreme, if $M_1=M_2$ then $\chi(M_1\cap M_2)=\chi(M_1)$. This raises the following question: what happens between these extremes, when the two matroids are \emph{similar}? 

In this paper we study the case where both matroids come from the same underlying matroid. Given a matroid $M$ on $E$ and sets $X,Y\subseteq E$, let
\[
    M_X=M|(E\setminus Y)\oplus \Mf(Y),\qquad M_Y=M|(E\setminus X)\oplus \Mf(X),
\]
where $\oplus$ denotes the direct sum and $\Mf(S)$ is the free matroid on ground set $S$. Thus, $M_X$ and $M_Y$ are obtained from $M$ by turning the elements of $Y$ and $X$, respectively, into coloops. The two matroids agree on $E\setminus (X\cup Y)$, and in particular coincide when $X=Y$. The main question of this paper is whether this shared structure leads to better covering bounds than those known for arbitrary pairs of matroids. More precisely, if $M_X$ and $M_Y$ are both $k$-colorable, how close to $k$ can we bound the covering number of their intersection?

\subsection{Our results}

We say that a set $S\subseteq E$ is \emph{$k$-colorable in a matroid $M$} if it can be partitioned into $k$ independent sets of $M$. When the matroid is clear from context, we simply say that $S$ is \textit{$k$-colorable}. Formally, the objects we study are the following.

\begin{definition}\label{def:coherent}
Let $M$ be a matroid on $E$ and let $X,Y\subseteq E$. A set $F\subseteq E$ is \emph{coherently independent} if $F\setminus X\in\I(M)$ and $F\setminus Y\in\I(M)$. A \emph{coherent $k$-coloring} is a partition $E=E_1\sqcup\dots\sqcup E_k$ into coherently independent sets. We denote by $\chi(M;X,Y)$ the least $k$ for which a coherent $k$-coloring exists.
\end{definition}

By the definition of $M_X$ and $M_Y$, a set $F$ is coherently independent if and only if it is independent in both $M_X$ and $M_Y$. Thus $\chi(M;X,Y)=\chi(M_X\cap M_Y)$. Moreover, $\chi(M_X)=\chi(M|(E\setminus Y))$ and $\chi(M_Y)=\chi(M|(E\setminus X))$ whenever these are positive. Hence, if $E\setminus X$ and $E\setminus Y$ are both $k$-colorable in $M$, then $\chi(M;X,Y)\leq 2k-1$  by the result of Berger and Guo~\cite{berger2024coloring}; the weaker bound $2k$ is immediate, by coloring $E\setminus Y$ with $k$ colors and $Y$ with $k$ further colors.

If $M$ is strongly base orderable, then so are $M_X$ and $M_Y$, and a theorem of Davies and McDiarmid~\cite{davies1976disjoint} gives $\chi(M;X,Y)\le k$; this applies, for instance, to gammoids and transversal matroids. For arbitrary matroids, the Aharoni--Berger--Ziv conjecture implies that $\chi(M;X,Y)\le k+1$. This bound would be best possible even in our setting with $|X|=|Y|=1$: in Appendix~\ref{sec:binary} we give a binary matroid of rank $4$ on $9$ elements and $x,y\in E$ such that $E\setminus\{x\}$ and $E\setminus\{y\}$ each partition into two bases, but $\chi(M;\{x\},\{y\})=3$.

Our goal is therefore to bound $\chi(M;X,Y)$ as close to $k+1$ as possible when $E\setminus X$ and $E\setminus Y$ are both $k$-colorable in $M$. In particular, we ask how much the general $2k$ bound can be improved, both existentially and in polynomial time. The main contribution is improving the polynomial-time bound of $2k$ to $\lceil 3k/2\rceil$.

\begin{theorem}\label{thm:threehalves}
If $E\setminus X$ and $E\setminus Y$ are $k$-colorable, then $\chi(M;X,Y)\le k+\lceil k/2\rceil=\lceil 3k/2\rceil$. Moreover, a coherent $\lceil 3k/2\rceil$-coloring can be found in polynomial time, given an independence oracle for $M$.
\end{theorem}

Unlike classical cases such as strongly base orderable matroids~\cite{davies1976disjoint} and branching decompositions~\cite{edmonds1973edge}, where the covering number of the intersection equals the maximum of the individual covering numbers, equality need not hold in our setting, even for $k=2$. Nevertheless, Theorem~\ref{thm:threehalves} gives a uniform improvement over the general factor $2$, with a polynomial-time algorithm. To our knowledge, this is the first uniform polynomial-time improvement over the factor $2$ for a class of matroid intersections in which equality is not guaranteed.

We also prove a stronger, albeit existential, bound.

\begin{theorem}\label{thm:fourthirds}
If $E\setminus X$ and $E\setminus Y$ are $k$-colorable, then $\chi(M;X,Y)\le k+\lceil k/3\rceil=\lceil 4k/3\rceil$. In particular, $\chi(M;X,Y)\le k+1$ for $k\le3$.
\end{theorem}

This improves our algorithmic bound for $k=3$ and $k\ge5$; for $k=4$, the two bounds coincide. Unlike the preceding theorem, however, the proof does not give a polynomial-time algorithm. For $k=2$, Aharoni, Berger and Ziv~\cite{aharoni2012edge} already proved that three colors suffice for arbitrary pairs of matroids.

Although the common underlying matroid allows improved covering bounds, deciding whether $k$ colors suffice remains computationally hard. In fact, this is the case already for graphic matroids with $k=2$.

\begin{theorem}\label{thm:hardness}
Given a graph $G$ and $X,Y\subseteq E(G)$ such that $G-X$ and $G-Y$ are each the union of two forests, it is NP-complete to decide whether $\chi(M(G);X,Y)\le 2$.
\end{theorem}

The reduction also gives a graphic instance with $\chi(M(G);X,Y)=3$, and it can be modified so that $X$ and $Y$ are forests. In contrast to the binary example of Appendix~\ref{sec:binary}, two colors always suffice for graphic matroids when $X$ and $Y$ are single edges.

\begin{theorem}\label{thm:graphic}
Let $G=(V,E)$ be a graph with edges $x,y$ such that $G-x$ and $G-y$ are both the union of two forests. Then $\chi(M(G);\{x\},\{y\})\le2$.
\end{theorem}

Table~\ref{tab:results} summarizes our results.

\begin{table}[ht]
\centering\small
\begin{tabular}{@{}lllll@{}}
\toprule
Matroid class & $k$ & $X,Y$ & Result & Reference\\
\midrule
arbitrary & arbitrary & arbitrary & $\chi\le\lceil 3k/2\rceil$, polynomial time & Theorem~\ref{thm:threehalves}\\
arbitrary & arbitrary & arbitrary & $\chi\le\lceil 4k/3\rceil$, existential & Theorem~\ref{thm:fourthirds}\\
graphic & $2$ & arbitrary & deciding $\chi\le2$ is NP-complete & Theorem~\ref{thm:hardness}\\
graphic & $2$ & singletons & $\chi\le 2$ & Theorem~\ref{thm:graphic}\\
\bottomrule
\end{tabular}
\caption{Results for instances in which $E\setminus X$ and $E\setminus Y$ are $k$-colorable.}
\label{tab:results}
\end{table}

\subsection{Tools and techniques}

The two upper bounds use different approaches. The proof of Theorem~\ref{thm:threehalves} fixes a $k$-coloring of $E\setminus X$ in advance. It then colors the elements of $X$ and adjusts the colors of the elements of $Z=E\setminus(X\cup Y)$ by a single application of the matroid union theorem. This gives the claimed polynomial-time algorithm.

The proof of Theorem~\ref{thm:fourthirds} relies on a topological theorem of Aharoni and Berger~\cite{aharoni2006intersection}, whose proof is a fixed-point type argument. We seek a coloring using $k$ colors for the elements of $Z$, chosen jointly with colorings of $X$ and $Y$, and reserve $b=\lceil k/3\rceil$ further colors for elements of $Z$ that cannot be colored in this way. The admissible colorings are the common independent sets of two auxiliary matroids on $Z\times[k]$, and the remaining elements are controlled by the dual of the $b$-fold union of the matroid $M|Z$, which is denoted by $(M|Z)^{\vee b}$. The main new ingredients are a connectivity estimate for intersections of two quotients of a common matroid (Lemma~\ref{lem:directional}), and the observation that the relevant connectivity conditions only need to be checked on sets $S\subseteq Z$ for which $\rk_{(M|Z)^{\vee b}}(S)=b\cdot\rk_{M|Z}(S)$.

The hardness proof in Section~\ref{sec:hardness} is a reduction from packing two rainbow spanning trees, which is NP-complete by B\'erczi, Cs\'aji, and Kir\'aly~\cite{berczi2023complexity} and H\"orsch, Kaiser, and Kriesell~\cite{horsch2024rainbow}. Applied to a suitably colored $K_4$, it yields the graphic example mentioned above. For Theorem~\ref{thm:graphic}, we first reduce to the case that $E$ is a circuit of $M(G)^{\vee 2}$, that is, a $(2,2)$-circuit, and then split off a vertex of degree three. An uncrossing argument on tight sets shows that some splitting preserves the hypothesis.

\subsection{Motivations and Connections}

The study of coherent colorings was also suggested by two related problems. Although neither leads directly to an application of our results, both illustrate situations in which such colorings arise naturally.

The first concerns matroid equitability, conjectured by Fekete and Szabó~\cite{fekete2011equitable} and recently proved by Akrami, Liu, Raj, and Végh~\cite{akrami2026matroids}; a weighted extension was subsequently obtained by Bérczi, Liu, Reis, and Tarnawski~\cite{berczi2026weighted}. The equitability theorem states that if the ground set $S$ of a matroid $N$ can be partitioned into two bases, then for every $X\subseteq S$ there is such a partition $S=B_1\sqcup B_2$ with $||B_1\cap X|-|B_2\cap X||\le1$. This problem can be expressed as a coherent coloring question. We may assume that $|X|=2a$ is even, since otherwise we can remove one element from $X$. Let $r$ be the rank of $N$, introduce a disjoint set $Y$ of size $2a$, and let $M$ be the rank-$r$ truncation of the direct sum of $N$ and the uniform matroid of rank $a$ on $Y$. Then both $E\setminus X$ and $E\setminus Y$, where $E=S\cup Y$, are $2$-colorable in $M$. Suppose that $E=C_1\sqcup C_2$ is a coherent $2$-coloring. Since $C_i\setminus Y$ is independent in $N$, the sets $B_i=C_i\cap S$ form two bases of $N$. Moreover, $|C_i\cap Y|\le a$, and hence $|C_i\cap Y|=a$ for $i=1,2$. Since $C_i\setminus X$ is independent in the rank-$r$ matroid $M$, it follows that $|B_i\cap X|\ge a$. Consequently, $|B_1\cap X|=|B_2\cap X|=a$, giving an equitable partition.

Another question arose in a recent work on measurable matroids~\cite{berczi2026measurable}. We briefly explain the connection, referring to that paper for precise definitions and details. Measurable matroids are measure-theoretic analogues of finite matroids, with an augmentation axiom formulated in terms of measure rather than cardinality. Given a measurable matroid $N$, consider the family of sets that can be partitioned into two independent sets of $N$. To verify the augmentation axiom for this family, let $A,B$ be two such sets with $\mu(A)\le\mu(B)$. We seek a set $C$ in the same family such that $A\subseteq C\subseteq A\cup B$ and $\mu(C)\ge\mu(B)$. If $A\cup B$ admitted a coherent $2$-coloring with $X=A\setminus B$ and $Y=B\setminus A$, then each color class would induce independent sets in both $A$ and $B$. Applying the augmentation axiom of $N$ to the corresponding pairs would give the required set $C$. Although such coherent colorings need not exist, this connection was one of the reasons for studying the problem.

\medskip

\paragraph{Organization.}

The rest of the paper is organized as follows. Section~\ref{sec:prelim} collects basic notation and the topological tools of Aharoni and Berger in the form we use them. Sections~\ref{sec:threehalves} and~\ref{sec:fourthirds} prove the polynomial-time and the existential upper bounds, respectively. Section~\ref{sec:hardness} establishes NP-completeness for graphic matroids, while Section~\ref{sec:graphic} treats the case of graphic matroids with singletons $X=\{x\}$, $Y=\{y\}$. Section~\ref{sec:open} lists open problems. The binary example is given in Appendix~\ref{sec:binary}.

\section{Preliminaries}\label{sec:prelim}

In this section, we collect the notation and background used throughout the paper. We recall basic definitions and results concerning matroids, matroid union, quotients, and parallel extensions, and review the topological tools of Aharoni and Berger used in our proofs.

\subsection{Matroids}

For basic definitions on matroids, we refer the reader to~\cite{oxley2011matroid}. Let $M$ be a matroid on a finite ground set $E$. We write $\rk_M$ for its \textit{rank function} and $\I(M)$ for its \textit{family of independent sets}. For $S\subseteq E$, we denote \textit{restriction}, \textit{deletion}, and \textit{contraction} by $M|S$, $M\setminus S=M|(E\setminus S)$, and $M/S$, respectively. The rank function of $M/S$ is given by $\rk_{M/S}(T)=\rk_M(S\cup T)-\rk_M(S)$ for $T\subseteq E\setminus S$. We write $M^*$ for the \textit{dual matroid}, whose rank function satisfies $\rk_{M^*}(S)=|S|-\rk_M(E)+\rk_M(E\setminus S)$ for every $S\subseteq E$.

A set $F\subseteq E$ is a \textit{flat} of $M$ if $\rk_M(F\cup\{e\})>\rk_M(F)$ for every $e\in E\setminus F$. A set $F\subseteq E$ is \textit{cyclic} if $M|F$ has no coloops, or equivalently, if $F$ is a union of circuits. We write $\Mf(S)$ for the \textit{free matroid} on $S$ and $M\oplus N$ for the \textit{direct sum} of two matroids on disjoint ground sets. We will use the following folklore relation between flats and cyclic sets; we include a proof to keep the paper self-contained.

\begin{lemma}\label{lem:cyclic-flat}
A set $F\subseteq E$ is cyclic in $M$ if and only if $E\setminus F$ is a flat of $M^*$.
\end{lemma}
\begin{proof}
By the dual rank formula, for $e\in F$ we have $\rk_{M^*}((E\setminus F)\cup\{e\})-\rk_{M^*}(E\setminus F)=1+\rk_M(F\setminus\{e\})-\rk_M(F)$, which is $1$ if and only if $e$ is not a coloop of $M|F$.
\end{proof}

For matroids $M_1,\dots,M_b$ on the same ground set $E$, the sets $I_1\cup\dots\cup I_b$ with $I_j\in\I(M_j)$ form the independent sets of a matroid $M_1\vee\dots\vee M_b$, called the \textit{union}, whose rank function is given by
\begin{equation}\label{eq:union}
\rk_{M_1\vee\dots\vee M_b}(S)=\min_{T\subseteq S}\Bigl(|S\setminus T|+\sum_{j=1}^b\rk_{M_j}(T)\Bigr).
\end{equation}
for every $S\subseteq E$~\cite{edmonds1968partition}. The union may always be represented with disjoint $I_j$. We write $M^{\vee b}$ for the union of $b$ copies of $M$; its independent sets are precisely the $b$-colorable sets of $M$. For the graphic matroid $M(G)$ of a graph $G$, the matroid $M(G)^{\vee 2}$ consists of the edge sets that are unions of two forests. By Nash-Williams' theorem~\cite{nashwilliams1964decomposition}, an edge set $S\subseteq E(G)$ is independent in $M(G)^{\vee 2}$ if and only if $\ii_S(U)\le 2(|U|-1)$ for every nonempty $U\subseteq V(G)$, where $\ii_S(U)$ denotes the number of edges of $S$ with both ends in $U$. Note that $\ii$ is supermodular, see e.g.~\cite{frank2011connections}.

A matroid $N$ on $E$ is a \textit{quotient} of $M$ (which is also defined on ground set $E$) if
\begin{equation}\label{eq:quotient}
\rk_N(T)-\rk_N(S)\le\rk_M(T)-\rk_M(S)\qquad\text{for all }S\subseteq T\subseteq E.
\end{equation}
Taking $S=\emptyset$ in~\eqref{eq:quotient} gives
\begin{equation}\label{eq:quotient-rank}
\rk_N(T)\le\rk_M(T)\qquad\text{for all }T\subseteq E.
\end{equation}
Since $\rk_M(T)-\rk_M(S)\le|T\setminus S|$, every matroid on $E$ is a quotient of the free matroid $\Mf(E)$.
Moreover, if $M$ is a matroid on a disjoint union $E\sqcup U$, then $M/U$ is a quotient of $M|E$. Restrictions of a quotient pair also form a quotient pair. 

Finally, for a matroid $M$ on $E$ and an integer $k\ge1$, the \emph{$k$-fold parallel extension} of $M$ is the matroid on $E\times[k]$ obtained by replacing each element $e\in E$ with $k$ parallel copies $(e,1),\dots,(e,k)$, where copies of a loop are loops. Writing $\pi:E\times[k]\to E$ for the projection, the rank of a set $S\subseteq E\times[k]$ in the parallel extension is $\rk_M(\pi(S))$. Its flats are exactly the sets $F\times[k]$ with $F$ a flat of $M$.

\subsection{Coherent colorings}

Let $M$ be a matroid on $E$ and let $X,Y\subseteq E$. Elements of $X\cap Y$ impose no constraint on a coherent coloring, since they are excluded from both independence conditions. They can therefore be placed in any color class, and we may assume throughout that $X\cap Y=\emptyset$. We write $Z=E\setminus(X\cup Y)$, so that $E\setminus Y=X\sqcup Z$ and $E\setminus X=Y\sqcup Z$.

A set $F\subseteq E$ is coherently independent if and only if $F\cap(X\cup Z)$ and $F\cap(Y\cup Z)$ are both independent in $M$. In particular, every independent subset of $X\cup Z$ or $Y\cup Z$ is coherently independent. As noted in the introduction, $\chi(M;X,Y)=\chi(M_X\cap M_Y)$.

For a graph $G=(V,E)$ with $M=M(G)$ and $X=\{x\}$, $Y=\{y\}$, a coherent $2$-coloring is a partition $E=E_1\sqcup E_2$ such that $E_i\setminus\{x\}$ and $E_i\setminus\{y\}$ are forests for $i=1,2$. For a graph $G$, we write $G-e$ for the graph obtained by deleting a single edge or vertex $e$, and $G-F$ for the graph obtained by deleting a set $F$ of edges.
For $v\in V$, $\deg(v)$ denotes the degree of $v$, where parallel edges are counted with multiplicity. For $U\subseteq V$, $E[U]$ denotes the set of edges with both ends in $U$, and for $C\subseteq E$, $V(C)$ denotes the set of vertices incident to an edge of $C$.

\subsection{Topological tools}\label{sec:topology}

Theorem~\ref{thm:fourthirds} is proved using a Hall-type theorem of Aharoni and Berger in which the size of a neighbourhood is replaced by the topological connectivity of a simplicial complex. We collect the necessary definitions and results from~\cite{aharoni2006intersection} here.

A \emph{simplicial complex} $\C$ on a finite set $E$ is a nonempty family of subsets of $E$ closed under taking subsets. 
Singleton members of $\C$ are called vertices of $\C$. 
For $S\subseteq E$, let $\C[S]=\{F\in\C\colon F\subseteq S\}$. For a vertex $e$ of $\C$, let $\C-e=\C[E\setminus\{e\}]$ and let $\lk_\C(e)=\{F\subseteq E\setminus\{e\}\colon F\cup\{e\}\in\C\}$ be the \emph{link} of $e$.

The geometric realization of $\C$ is $\bigcup_{F\in\C}\operatorname{conv}\{u_e: e\in F\}\subseteq\mathbb{R}^E$, where $u_e$ denotes the unit vector associated with $e\in E$ in $\mathbb{R}^E$. 
Following~\cite{aharoni2006intersection}, let $\eta(\C)$ be the topological connectivity of the geometric realization of $\C$ plus $2$. More precisely, for $q\ge0$, the inequality $\eta(\C)\ge q+2$ means that every continuous map from an $i$-dimensional sphere into the geometric realization of $\C$ extends to the $(i+1)$-dimensional ball, for every $0\le i\le q$. 
We then have $\eta(\{\emptyset\})=0$, $\eta(\C)\ge1$ if and only if $\C$ has a nonempty face, and $\eta(\C)\ge2$ if and only if its geometric realization is nonempty and path-connected. A complex is a \emph{cone} if some vertex belongs to every maximal face; in this case $\eta(\C)=\infty$.
We will use the following basic property of $\eta$~\cite[Corollary~2.4]{aharoni2006intersection}.

\begin{lemma}[\cite{aharoni2006intersection}]\label{lem:link}
For every simplicial complex $\C$ and every vertex $e$ of $\C$,
\[
\eta(\C)\ge\min\left\{\eta(\C-e),\ \eta\left(\lk_\C(e)\right)+1\right\}.
\]
\end{lemma}

To verify the hypothesis of the topological Hall theorem below, we need lower bounds on the connectivity of intersections of matroid complexes. For matroids $M_1,\dots,M_k$ on the same ground set $E$, the family $\I(M_1)\cap\dots\cap\I(M_k)$ is a simplicial complex. Let $\nu(M_1,\dots,M_k)$ denote the largest size of a common independent set; the following bound was proved in ~\cite[Theorem~6.5]{aharoni2006intersection}.

\begin{theorem}[\cite{aharoni2006intersection}]\label{thm:nu}
For matroids $M_1,\dots,M_k$ on the same ground set $E$,
\[\eta\bigl(\I(M_1)\cap\dots\cap\I(M_k)\bigr)\ge\nu(M_1,\dots,M_k)/k.\]
\end{theorem}

The key tool is a matroidal version of the topological Hall theorem of Aharoni and Haxell~\cite{aharoni2000hall} and Meshulam~\cite{meshulam2001clique}, given in~\cite[Theorem~4.5]{aharoni2006intersection}.

\begin{theorem}[\cite{aharoni2006intersection}]\label{thm:mchall}
Let $M$ be a matroid and $\C$ a simplicial complex on the same ground set $E$. Suppose that
\[
\eta(\C[S])\ge\rk_M(E)-\rk_M(E\setminus S)
\]
for every $S\subseteq E$ such that $E\setminus S$ is a flat of $M$. Then $\C$ contains a basis of $M$.
\end{theorem}

The right-hand side is the rank of the contraction $M/(E\setminus S)$. To see Theorem~\ref{thm:mchall} as a Hall-type statement, take $\C=\I(N)$ for a second matroid $N$ on $E$. Then $\eta(\I(N)[S])\ge\rk_N(S)$ by Theorem~\ref{thm:nu} with $k=1$. Thus, the inequalities $\rk_N(S)+\rk_M(E\setminus S)\ge\rk_M(E)$ imply the hypothesis of Theorem~\ref{thm:mchall}. By the matroid intersection theorem~\cite{edmonds1979intersection}, these are exactly the inequalities characterizing the existence of a common independent set of size $\rk_M(E)$. For a general complex, connectivity of $\C[S]$ plays the role of rank. It suffices to check complements of flats of $M$, because if $E\setminus S$ is not a flat, then some $e\in S$ is a coloop of $M^*|S$, whose independence complex is a cone, as used in the proof of~\cite{aharoni2006intersection}.

Aharoni and Berger also proved~\cite[Lemma~6.9]{aharoni2006intersection} that $\eta(\I(M)\cap\I(N))\ge\rk_M(E)+\rk_N(E)-|E|$. In Section~\ref{sec:fourthirds} we strengthen this estimate (Lemmas~\ref{lem:lambda-quotient} and~\ref{lem:directional}). In particular, when $M$ and $N$ are quotients of a common matroid, the term $|E|$ can be replaced by the rank of that matroid. We use this bound together with the case $k=2$ of Theorem~\ref{thm:nu}.

\section{Polynomial time \texorpdfstring{$3/2$}{3/2}-approximate coloring}\label{sec:threehalves}

In this section we prove Theorem~\ref{thm:threehalves}.

 Throughout this section, let $M$ be a matroid on ground set $E$, $X,Y\subseteq E$ be disjoint subsets with $E\setminus X$ and $E\setminus Y$ being $k$-colorable. We write $Z=E\setminus(X\cup Y)$.

The algorithm fixes a $k$-coloring of $E\setminus X$. It then colors the elements of $X$ and, if necessary, recolors some elements of $Z$. Both steps use the matroid union algorithm. We first explain the construction and then give the pseudocode in Algorithm~\ref{alg:cohcol}.

Compute a $k$-coloring $E\setminus X$, say $E\setminus X=F_1\sqcup\cdots\sqcup F_k$ with $F_i\in\I(M)$, and let $Z_i=F_i\cap Z$ and $Y_i=F_i\cap Y$ for $i\in[k]$. In particular, $Z=Z_1\sqcup\cdots\sqcup Z_k$, where each $Z_i$ is independent in $M$.

\begin{figure}[t]
\centering
\begin{tikzpicture}[x=1cm,y=0.85cm,lab/.style={font=\footnotesize}]
  \colorlet{c1}{blue!22}\colorlet{c2}{green!25}\colorlet{c3}{orange!30}
  \foreach \i/\col/\s in {1/c1/5.2,2/c2/4.0,3/c3/6.0}{
    \pgfmathsetmacro{\yt}{4-\i}
    \fill[\col] (0,\yt-1) rectangle (2,\yt);
    \fill[\col] (2,\yt-1) rectangle (\s,\yt);
    \node[lab] at (1,\yt-0.5) {$P_{\i}\cap X$};
    \node[lab] at ({(2+\s)/2},\yt-0.5) {$P_{\i}\cap Z_{\i}$};
    \fill[pattern=north east lines,pattern color=gray!70] (\s,\yt-1) rectangle (7.6,\yt);
  }
  \fill[pattern=north east lines,pattern color=gray!70] (0,-1.2) rectangle (2,0);
  \draw[thick] (0,-1.2) rectangle (2,3);
  \draw (0,0)--(2,0);
  \draw[thick] (2,0) rectangle (7.6,3);
  \draw[thick] (7.6,0) rectangle (9.6,3);
  \foreach \y in {1,2}{\draw (0,\y)--(9.6,\y);}
  \foreach \i in {1,2,3}{
    \pgfmathsetmacro{\yt}{4-\i}
    \draw[orange!80!black,very thick] (2.04,\yt-0.96) rectangle (9.56,\yt-0.04);
    \node[lab,anchor=west] at (9.7,\yt-0.5) {$F_{\i}$};
    \node[lab] at (8.6,\yt-0.5) {$Y_{\i}$};
  }
  \node at (1,3.4) {$X$};
  \node at (4.8,3.4) {$Z=Z_1\sqcup Z_2\sqcup Z_3$};
  \node at (8.6,3.4) {$Y$};
  \node[lab,fill=white,inner sep=1.5pt] at (6.6,1.5) {$Q_1\cup\dots\cup Q_b$};
  \node[lab,fill=white,inner sep=1.5pt] at (1,-0.6) {$Q_1\cup\dots\cup Q_b$};
\end{tikzpicture}
\caption{The setting of Section~\ref{sec:threehalves} for $k=3$. The coloring $F_1,F_2,F_3$ of $Y\cup Z$ is fixed in advance and partitions $Z$ into $Z_1,Z_2,Z_3$. Each $P_i$ is an independent subset of $X\cup Z_i$; the remaining elements of $X\cup Z$ (hatched) are partitioned into the independent sets $Q_1,\dots,Q_b$. The resulting coherent coloring has classes $P_i\cup Y_i$ and $Q_j$.}
\label{fig:threehalves}
\end{figure}
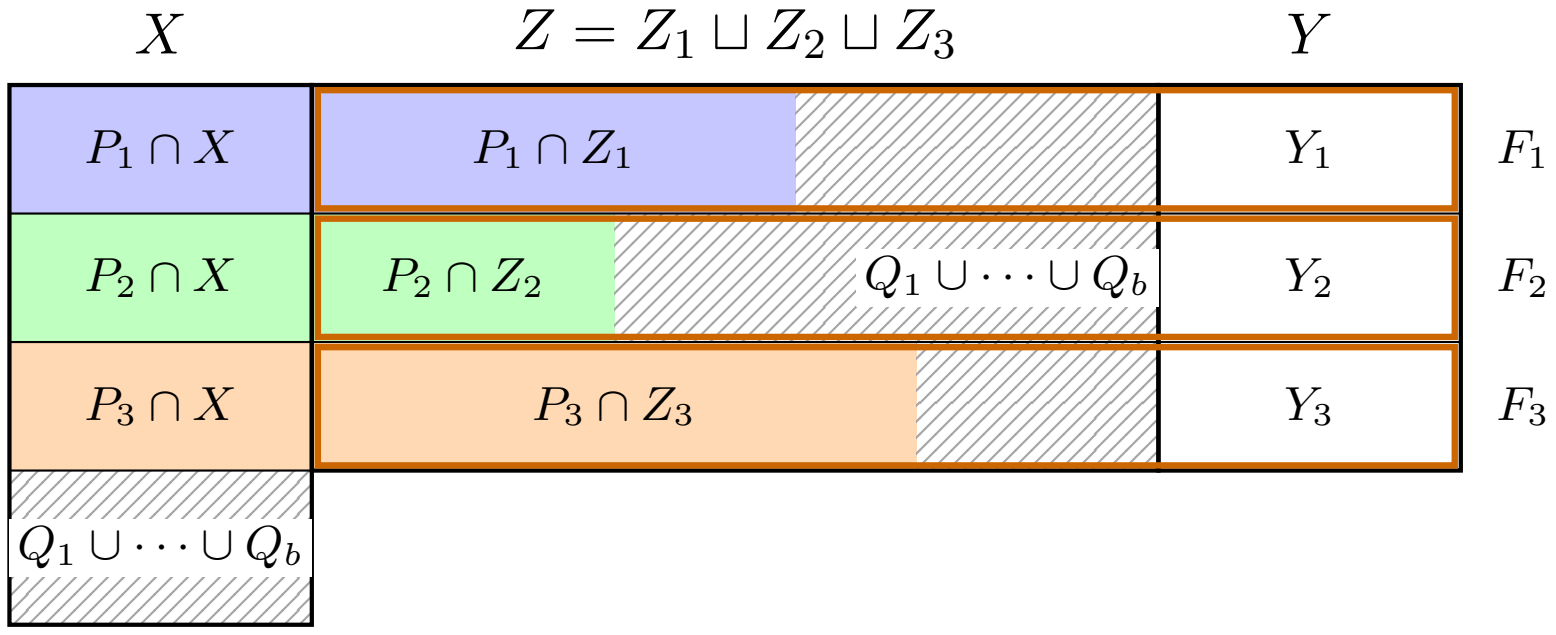

With $b=\lceil k/2\rceil$, we seek a partition of $E\setminus Y=X\cup Z$ of the form
\begin{equation}\label{eq:32part}
X\cup Z=P_1\sqcup\cdots\sqcup P_k\sqcup Q_1\sqcup\cdots\sqcup Q_b,
\text{ where } P_i\subseteq X\cup Z_i\ \forall\ i\in [k] \text{ and } P_i,Q_j\in\I(M)\ \forall\ i\in [k], j\in [b].
\end{equation}
The output consists of the classes $P_i\cup Y_i$ for $i\in[k]$ and $Q_j$ for $j\in[b]$. Thus every element of $Z$ either keeps its original color $i$, in which case it belongs to $P_i$, or moves to one of the additional classes $Q_j$; the elements of $X$ may go anywhere. See Figure~\ref{fig:threehalves} for an illustration.

To find such a partition, we use matroids $N_1,\dots,N_{k+b}$ on the common ground set $X\cup Z$. For $i\in[k]$, let $N_i$ be $M|(X\cup Z_i)$ together with loops on $Z\setminus Z_i$, and for $j\in[b]$ let $N_{k+j}=M|(X\cup Z)$. A partition satisfying \eqref{eq:32part} is precisely a partition into independent sets of these matroids. In the pseudocode, $\Call{MatroidUnion}{S;\,N_1,\dots,N_t}$ denotes the standard matroid union algorithm, returning a partition $S=I_1\sqcup\cdots\sqcup I_t$ with $I_i\in\I(N_i)$ whenever such a partition exists.

\begin{algorithm}[H]
\caption{Coherent coloring by matroid union}\label{alg:cohcol}
\begin{algorithmic}[1]
\Require A matroid $M$ on $E$, disjoint sets $X,Y\subseteq E$, and an integer $k\ge1$ such that $E\setminus X$ and $E\setminus Y$ are $k$-colorable in $M$.
\Ensure A coherent coloring of $E$ with at most $k+\lceil k/2\rceil$ colors.
\State $Z\gets E\setminus(X\cup Y)$ and $b\gets\lceil k/2\rceil$.
\State $(F_1,\dots,F_k)\gets\Call{MatroidUnion}{E\setminus X;\ \text{$k$ copies of }M|(E\setminus X)}$.
\For{$i=1,\dots,k$}
    \State $Z_i\gets F_i\cap Z$ and $Y_i\gets F_i\cap Y$.
    \State Let $N_i$ be $M|(X\cup Z_i)$ with loops on $Z\setminus Z_i$.
\EndFor
\For{$j=1,\dots,b$}
    \State $N_{k+j}\gets M|(X\cup Z)$.
\EndFor
\State $(P_1,\dots,P_k,Q_1,\dots,Q_b)\gets\Call{MatroidUnion}{X\cup Z;\ N_1,\dots,N_{k+b}}$.
\State \Return $(P_1\cup Y_1,\dots,P_k\cup Y_k,Q_1,\dots,Q_b)$.
\end{algorithmic}
\end{algorithm}

We first verify that a partition satisfying \eqref{eq:32part} gives a coherent coloring.

\begin{lemma}\label{lem:32correctness}
Every partition satisfying \eqref{eq:32part} yields a coherent $(k+b)$-coloring
\[
E=\bigsqcup_{i=1}^k(P_i\cup Y_i)\ \sqcup\ \bigsqcup_{j=1}^b Q_j.
\]
\end{lemma}
\begin{proof}
For $E_i=P_i\cup Y_i$ we have $E_i\setminus Y=P_i\in\I(M)$ and $E_i\setminus X=(P_i\cap Z)\cup Y_i\subseteq Z_i\cup Y_i=F_i$, which is independent. Each $Q_j$ is an independent subset of $X\cup Z$, hence coherently independent.
\end{proof}

The existence of such a partition can be characterized using the matroid union theorem. For $S\subseteq X\cup Z$, write
\[
\sigma(S)=\sum_{i=1}^k\rk_M\bigl((S\cap X)\cup(S\cap Z_i)\bigr).
\]

\begin{lemma}\label{lem:32union}
A partition satisfying \eqref{eq:32part} exists if and only if $|S|-\sigma(S)\le b\cdot\rk_M(S)$ for every $S\subseteq X\cup Z$. If it exists, it can be found in polynomial time.
\end{lemma}
\begin{proof}
By the matroid union theorem, $X\cup Z$ is independent in $N_1\vee\cdots\vee N_{k+b}$ if and only if $|S|\le\sum_{i=1}^{k+b}\rk_{N_i}(S)$ for every $S\subseteq X\cup Z$. Since $\rk_{N_i}(S)=\rk_M((S\cap X)\cup(S\cap Z_i))$ for $i\in[k]$ and $\rk_{N_{k+j}}(S)=\rk_M(S)$ for $j\in[b]$, this is exactly the stated condition. The matroid union algorithm of Edmonds~\cite{edmonds1968partition} then finds the partition in polynomial time. Independence oracles for $N_1,\dots,N_{k+b}$ are obtained directly from the oracle for $M$.
\end{proof}

It remains to verify the condition of Lemma~\ref{lem:32union} for $b=\lceil k/2\rceil$. Taking $P_i=Z_i$ and a $k$-coloring of $X$ as $Q_1,\dots,Q_k$ shows that $b=k$ always suffices. Moving some elements of $Z$ out of $P_1,\dots,P_k$ allows smaller $b$. Since $X\cup Z=E\setminus Y$ is $k$-colorable, the matroid union theorem gives
\begin{equation}\label{eq:32density}
|S|\le k\cdot\rk_M(S)
\end{equation}
for every $S\subseteq X\cup Z$.

We begin with a bound on $|S|-\sigma(S)$ in terms of the rank of $S\cap X$.

\begin{lemma}\label{lem:32first}
For every $S\subseteq X\cup Z$, we have $|S|-\sigma(S)\le k\cdot\rk_M(S\cap X)$.
\end{lemma}
\begin{proof}
Since $S=(S\cap X)\sqcup(S\cap Z_1)\sqcup\cdots\sqcup(S\cap Z_k)$ and $S\cap Z_i\subseteq Z_i$ is independent,
\[
|S|-\sigma(S)
=|S\cap X|+\sum_{i=1}^k\bigl(|S\cap Z_i|-\rk_M((S\cap X)\cup(S\cap Z_i))\bigr)
\le |S\cap X|\le k\cdot\rk_M(S\cap X),
\]
where the last step follows from~\eqref{eq:32density}.
\end{proof}

Submodularity gives a complementary bound that becomes stronger as the rank of $S\cap X$ increases.

\begin{lemma}\label{lem:32second}
For every $S\subseteq X\cup Z$, we have
$|S|-\sigma(S)\le (k-1)\cdot\bigl(\rk_M(S)-\rk_M(S\cap X)\bigr)$.
\end{lemma}
\begin{proof}
For pairwise disjoint sets $A,B_1,\dots,B_k$, repeated application of submodularity, in the form
\[
\rk_M\Bigl(A\cup\bigcup_{i=1}^{j}B_i\Bigr)+\rk_M(A\cup B_{j+1})
\ge\rk_M\Bigl(A\cup\bigcup_{i=1}^{j+1}B_i\Bigr)+\rk_M(A),
\]
gives
\[
\sum_{i=1}^k\rk_M(A\cup B_i)
\ge\rk_M\Bigl(A\cup\bigcup_{i=1}^k B_i\Bigr)+(k-1)\cdot\rk_M(A).
\]
With $A=S\cap X$ and $B_i=S\cap Z_i$, whose union is $S$, and~\eqref{eq:32density},
\[
|S|-\sigma(S)\le |S|-\rk_M(S)-(k-1)\cdot\rk_M(S\cap X)
\le(k-1)\cdot\bigl(\rk_M(S)-\rk_M(S\cap X)\bigr).\qedhere
\]
\end{proof}

Combining these two estimates gives the rank inequality needed to apply Lemma~\ref{lem:32union}.

\begin{lemma}\label{lem:32bound}
For every $S\subseteq X\cup Z$, we have
\[
|S|-\sigma(S)\le \frac{k(k-1)}{2k-1}\cdot\rk_M(S)\le\biggl\lceil\frac{k}{2}\biggr\rceil\cdot\rk_M(S).
\]
\end{lemma}
\begin{proof}
If $\rk_M(S)=0$, then $\rk_M(S\cap X)=0$ and $|S|-\sigma(S)\le0$ by Lemma~\ref{lem:32first}. Otherwise, let $\xi=\rk_M(S\cap X)/\rk_M(S)\in[0,1]$. By Lemmas~\ref{lem:32first} and~\ref{lem:32second},
\[
|S|-\sigma(S)\le\min\{k\xi,(k-1)(1-\xi)\}\cdot\rk_M(S).
\]
The first term is increasing and the second decreasing in $\xi$, so their minimum is at most their common value at $\xi=(k-1)/(2k-1)$, which is $k(k-1)/(2k-1)$. The last inequality follows from $k(k-1)/(2k-1)<k/2$.
\end{proof}

\begin{proof}[Proof of Theorem~\ref{thm:threehalves}]
We use Algorithm \ref{alg:cohcol}. 
The first call to matroid union in Algorithm~\ref{alg:cohcol} succeeds because $E\setminus X$ is $k$-colorable. By Lemma~\ref{lem:32bound}, the condition of Lemma~\ref{lem:32union} holds for $b=\lceil k/2\rceil$, so the second call also succeeds and produces a partition~\eqref{eq:32part}. By Lemma~\ref{lem:32correctness}, the output is a coherent $(k+b)=\lceil 3k/2\rceil$-coloring. Both calls to matroid union run in polynomial time using the independence oracle for $M$.
\end{proof}

\section{Existence of \texorpdfstring{$4/3$}{4/3}-approximate coloring}\label{sec:fourthirds}

Throughout this section, $E\setminus X$ and $E\setminus Y$ are $k$-colorable, $X\cap Y=\emptyset$, $Z=E\setminus(X\cup Y)$, and $N=M|Z$. For a set $R\subseteq Z\times[k]$ and $i\in[k]$ we write $R_i=\{z\in Z:(z,i)\in R\}$, and $\pi:Z\times[k]\to Z$ denotes the projection to $Z$.

\begin{theorem}\label{thm:buffer}
Let $b\ge1$ be an integer with $3b\ge k$. Then there is a partition
\[
E=E_1\sqcup\dots\sqcup E_k\sqcup H_1\sqcup\dots\sqcup H_b
\]
where each $E_i$ is coherently independent and each $H_j$ is an independent subset of $Z$. Moreover, $H_1\cup\dots\cup H_b$ can be chosen to be a maximum $b$-colorable subset of $Z$.
\end{theorem}

Since independent subsets of $Z$ are coherently independent, taking $b=\lceil k/3\rceil$ proves Theorem~\ref{thm:fourthirds}.

\paragraph{Overview.}
A coherent coloring must choose a color for every element of $Z$, together with colorings of $X$ and $Y$ compatible with it. We encode a coloring $c$ of a subset $Z'\subseteq Z$ by the set $\{(z,c(z)):z\in Z'\}\subseteq Z\times[k]$; these are exactly the sets $R$ that meet every $\{z\}\times[k]$ in at most one element, and then $R_1,\dots,R_k$ is the coloring of $\pi(R)$. For $U\in\{X,Y\}$ we define a matroid $M^U$ on $Z\times[k]$ whose independent sets are exactly the sets $R$ for which there is a partition $U_1\sqcup\dots\sqcup U_k$ of $U$ with $R_i\cup U_i\in\I(M)$ for all $i\in[k]$ (Lemma~\ref{lem:MU}). A set $R$ meeting every $\{z\}\times[k]$ at most once and independent in both $M^X$ and $M^Y$ yields a coherent $k$-coloring of $X\cup Y\cup\pi(R)$.

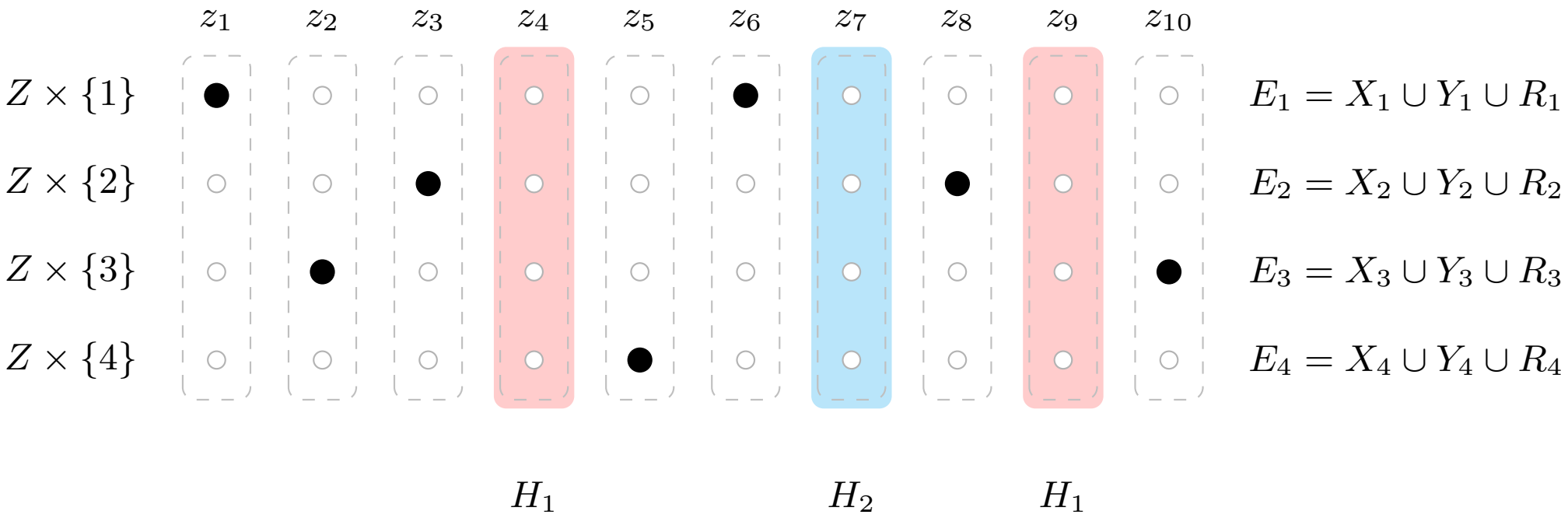
\begin{figure}[ht]
\centering
\begin{tikzpicture}[x=0.9cm,y=0.75cm,
  pt/.style={circle,draw=gray!60,fill=white,inner sep=1.5pt},
  sel/.style={circle,draw=black,fill=black,inner sep=2pt},
  lab/.style={font=\footnotesize}]
  \colorlet{h1}{red!20}\colorlet{h2}{cyan!25}
  \def\choice{1/1,2/3,3/2,4/0,5/4,6/1,7/0,8/2,9/0,10/3}
  \def\buf{4/h1/1,7/h2/2,9/h1/1}
  \foreach \c/\col/\j in \buf{
    \fill[\col,rounded corners=3pt] (\c-0.38,0.45) rectangle (\c+0.38,4.55);
    \node[lab] at (\c,-0.55) {$H_{\j}$};}
  \foreach \c in {1,...,10}{
    \draw[gray!50,dashed,rounded corners=3pt] (\c-0.32,0.55) rectangle (\c+0.32,4.45);
    \node[lab] at (\c,4.85) {$z_{\c}$};
    \foreach \i in {1,...,4}{\node[pt] at (\c,5-\i) {};}}
  \foreach \c/\i in \choice{
    \ifnum\i>0 \node[sel] at (\c,5-\i) {};\fi}
  \foreach \i in {1,...,4}{
    \node[lab,anchor=east] at (0.4,5-\i) {$Z\times\{\i\}$};
    \node[lab,anchor=west] at (10.6,5-\i) {$E_{\i}=X_{\i}\cup Y_{\i}\cup R_{\i}$};}
\end{tikzpicture}
\caption{The ground set $Z\times[k]$ of $L$ for $k=4$, $b=2$ and $|Z|=10$. The dashed boxes are the sets $\{z\}\times[k]$, which are parallel classes of $L$. A basis $R$ of $L$ (black) meets every $\{z\}\times[k]$ at most once, so it describes a coloring $R_1,\dots,R_k$ of $\pi(R)$. The shaded columns form $Z\setminus\pi(R)$, a maximum $b$-colorable subset of $Z$, partitioned into $H_1$ and $H_2$. If $R\in\I(M^X)\cap\I(M^Y)$, then $R_i$ extends to a coherently independent set $E_i=X_i\cup Y_i\cup R_i$.}
\label{fig:fourthirds}
\end{figure}

A coherent $k$-coloring corresponds to such a set $R$ with $\pi(R)=Z$, which need not exist (Theorem~\ref{thm:binary-ce}). Instead, we want $Z\setminus\pi(R)$ to be $b$-colorable to get a $(k+b)$-coloring. In matroid terms, we want $R$ to be independent in $M^X$ and in $M^Y$, and to be a basis of the $k$-fold parallel extension $L$ of $(N^{\vee b})^*$: this means independent sets of $L$ meet every $\{z\}\times[k]$ at most once, and the projections of bases of $L$ are exactly the complements of maximum $b$-colorable subsets of $Z$ (Lemma~\ref{lem:L}). See Figure \ref{fig:fourthirds} for an example of this construction. Such an $R$ exists by the Aharoni--Berger theorem (Theorem~\ref{thm:mchall}) applied to $L$ and the complex $\K=\I(M^X)\cap\I(M^Y)$, provided the connectivity of $\K$ is large enough on complements of flats of $L$.

We prove that the connectivity of $\K$ is large on complements of flats of $L$ using two facts. First, the complements of flats of $L$ are of the form $F\times[k]$ with $F$ cyclic in $N^{\vee b}$, and for these the required connectivity is exactly $|F|-b\cdot\rk_N(F)$ (Lemma~\ref{lem:L}). Second, the connectivity of $\K[F\times[k]]$ admits two lower bounds, $|F|/2$ and $2|F|-k\cdot\rk_N(F)$ (Corollary~\ref{cor:hall-lambda-nu} and Proposition~\ref{prop:estimates}); the first is good when $F$ has large rank and the second when $F$ has small rank. The two bounds together dominate $|F|-b\cdot\rk_N(F)$ exactly when $3b\ge k$.

\subsection{Connectivity of the complex of partial colorings}

In this subsection, we give a combinatorial sufficient condition for the existence of a basis of a matroid $L$ that is also a common independent set of two matroids $K_1$ and $K_2$. We introduce a new combinatorial quantity $\lambda(K_1,K_2)$ associated with the two matroids $K_1$ and $K_2$ and show that the topological connectivity of the simplicial complex $\I(K_1)\cap\I(K_2)$ is at least $\lambda(K_1,K_2)$ (Lemma~\ref{lem:directional}). We use this fact together with Theorems~\ref{thm:mchall} and~\ref{thm:nu} to derive the sufficient condition (Corollary~\ref{cor:hall-lambda-nu}).

For matroids $K_1,K_2$ on $V$ let
\[
\lambda(K_1,K_2)=\min_{S\subseteq V}\bigl(\rk_{K_1}(V)-\rk_{K_1}(S)+\rk_{K_2}(S)\bigr).
\]
Note that $\lambda$ is not symmetric in $K_1,K_2$. It is bounded from below as follows.

\begin{lemma}\label{lem:lambda-quotient}
If $K_1$ and $K_2$ are both quotients of a matroid $C$ on $V$, then $\lambda(K_1,K_2)\ge\rk_{K_1}(V)+\rk_{K_2}(V)-\rk_C(V)$.
\end{lemma}
\begin{proof}
Let $S\subseteq V$. By~\eqref{eq:quotient}, $\rk_{K_2}(V)-\rk_{K_2}(S)\le\rk_C(V)-\rk_C(S)$, and by~\eqref{eq:quotient-rank}, $\rk_C(S)\ge\rk_{K_1}(S)$. Hence $\rk_{K_2}(V)-\rk_{K_2}(S)\le\rk_C(V)-\rk_{K_1}(S)$, that is, $\rk_{K_1}(V)-\rk_{K_1}(S)+\rk_{K_2}(S)\ge\rk_{K_1}(V)+\rk_{K_2}(V)-\rk_C(V)$.
\end{proof}

Since every matroid on $V$ is a quotient of $\Mf(V)$, Lemma~\ref{lem:lambda-quotient} with $C=\Mf(V)$ gives $\lambda(K_1,K_2)\ge\rk_{K_1}(V)+\rk_{K_2}(V)-|V|$. Together with the following lemma, this gives $\eta(\I(K_1)\cap\I(K_2))\ge\rk_{K_1}(V)+\rk_{K_2}(V)-|V|$, which is~\cite[Lemma~6.9]{aharoni2006intersection}.

\begin{lemma}\label{lem:directional}
For matroids $K_1,K_2$ on $V$,
\[
\eta\bigl(\I(K_1)\cap\I(K_2)\bigr)\ge\lambda(K_1,K_2).
\]
\end{lemma}

\begin{proof}
We use induction on $|V|$. Let $\K'=\I(K_1)\cap\I(K_2)$. If $V=\emptyset$, then $\K'=\{\emptyset\}$ and $\eta(\K')=0=\lambda$. Let $V\neq\emptyset$. 
For matroids $A,B$ on a common ground set $W$ and $S\subseteq W$, let 
\[
g_{A,B}(S)=\rk_A(W)-\rk_A(S)+\rk_B(S). 
\]
Then, $\lambda(A, B)=\min_{S\subseteq W}g_{A,B}(S)$. 
Let $g=g_{K_1,K_2}$, $\rk_j=\rk_{K_j}$, and $\lambda=\lambda(K_1,K_2)$. For $v\in V$ we write $K_j\setminus v$ and $K_j/v$ for the deletion and contraction of $v$ in $K_j$. We use two simple observations.
\begin{enumerate}[label=(O\arabic*)]
\item If $v$ is a loop of $K_1$ or of $K_2$, then $v$ lies in no face of $\K'$, so $\K'$ coincides with the complex $\I(K_1\setminus v)\cap\I(K_2\setminus v)$ on $V\setminus\{v\}$. \label{obs:1}
\item If $v$ is a loop of neither matroid, then $\K'-v=\I(K_1\setminus v)\cap\I(K_2\setminus v)$ and $\lk_{\K'}(v)=\I(K_1/v)\cap\I(K_2/v)$, both on $V\setminus\{v\}$. \label{obs:2}
\end{enumerate}

\noindent \emph{Case 1: $v$ is a loop of $K_1$.} For $S\subseteq V\setminus\{v\}$ we have $\rk_1(S\cup\{v\})=\rk_1(S)$ and $\rk_2(S\cup\{v\})\ge\rk_2(S)$, so $g(S\cup\{v\})\ge g(S)$. Hence the minimum defining $\lambda$ is attained at some $S\subseteq V\setminus\{v\}$. Since $\rk_1(V\setminus\{v\})=\rk_1(V)$, we have $g_{K_1\setminus v,K_2\setminus v}(S)=g(S)$ for all $S\subseteq V\setminus\{v\}$, and therefore $\lambda(K_1\setminus v,K_2\setminus v)=\lambda$. By \ref{obs:1} and induction, $\eta(\K')\ge\lambda$.
\medskip

\noindent \emph{Case 2: $v$ is a loop of $K_2$ but not of $K_1$.} Let $S\subseteq V\setminus\{v\}$. Using $\rk_2(S\cup\{v\})=\rk_2(S)$,
\[
g_{K_1\setminus v,K_2\setminus v}(S)-g(S\cup\{v\})=\bigl(\rk_1(S\cup\{v\})-\rk_1(S)\bigr)-\bigl(\rk_1(V)-\rk_1(V\setminus\{v\})\bigr)\ge0,
\]
where the inequality is submodularity of $\rk_1$. Hence $\lambda(K_1\setminus v,K_2\setminus v)\ge\min_{S\subseteq V\setminus\{v\}}g(S\cup\{v\})\ge\lambda$. By \ref{obs:1} and induction, $\eta(\K')\ge\lambda$.

By Cases~1 and~2 we may assume that $K_1$ and $K_2$ are loopless.
\medskip

\noindent \emph{Case 3: $K_1$ is free.} Then $g(S)=|V\setminus S|+\rk_2(S)\ge\rk_2(V)=g(V)$ for every $S\subseteq V$, so $\lambda=\rk_2(V)$. Moreover $\K'=\I(K_2)$, and Theorem~\ref{thm:nu} with $s=1$ gives $\eta(\K')\ge\nu(K_2)=\rk_2(V)=\lambda$.
\medskip

\noindent \emph{Case 4: $K_1$ is not free.} Then $K_1$ has a circuit, and we choose an element $v$ of a circuit; $v$ is not a coloop of $K_1$, so $\rk_1(V\setminus\{v\})=\rk_1(V)$. We consider the deletion of $v$ and the contraction of $v$.
\begin{itemize}
\item \emph{Deletion.} For $S\subseteq V\setminus\{v\}$ we have $g_{K_1\setminus v,K_2\setminus v}(S)=g(S)\ge\lambda$, so $\lambda(K_1\setminus v,K_2\setminus v)\ge\lambda$.
\item \emph{Contraction.} Since $v$ is not a loop, $\rk_{K_j/v}(S)=\rk_j(S\cup\{v\})-1$ for $S\subseteq V\setminus\{v\}$ and $j=1,2$. Hence,
\[
g_{K_1/v,K_2/v}(S)=(\rk_1(V)-1)-(\rk_1(S\cup\{v\})-1)+(\rk_2(S\cup\{v\})-1)=g(S\cup\{v\})-1\ge\lambda-1,
\]
so $\lambda(K_1/v,K_2/v)\ge\lambda-1$.
\end{itemize}
By \ref{obs:2} and induction, $\eta(\K'-v)\ge\lambda$ and $\eta(\lk_{\K'}(v))\ge\lambda-1$. Lemma~\ref{lem:link} gives $\eta(\K')\ge\min\{\lambda,(\lambda-1)+1\}=\lambda$.

\end{proof}

Combining Lemma~\ref{lem:directional} with Theorems~\ref{thm:nu} and~\ref{thm:mchall}, we obtain the following sufficient condition for the existence of a common independent set that is a basis of a third matroid.

\begin{corollary}\label{cor:hall-lambda-nu}
Let $K_1,K_2,L$ be matroids on $V$. Suppose that
\[
\max\Bigl\{\lambda(K_1|W,K_2|W),\ \tfrac12\,\nu(K_1|W,K_2|W)\Bigr\}\ge\rk_L(V)-\rk_L(V\setminus W)
\]
for every $W\subseteq V$ such that $V\setminus W$ is a flat of $L$. Then $\I(K_1)\cap\I(K_2)$ contains a basis of $L$.
\end{corollary}
\begin{proof}
Let $\K'=\I(K_1)\cap\I(K_2)$ and $W\subseteq V$. Then $\K'[W]=\I(K_1|W)\cap\I(K_2|W)$, so $\eta(\K'[W])\ge\lambda(K_1|W,K_2|W)$ by Lemma~\ref{lem:directional} and $\eta(\K'[W])\ge\frac12\nu(K_1|W,K_2|W)$ by Theorem~\ref{thm:nu} with $k=2$. Hence the hypothesis of Theorem~\ref{thm:mchall} holds for $L$ and $\K'$.
\end{proof}

\begin{remark}
    The sufficient condition given in Corollary \ref{cor:hall-lambda-nu} is not necessary. For example, let $V=\{a,b,c,d\}$, let $K_1$ and $K_2$ be the partition matroids with classes $\{a,b\},\{c,d\}$ and $\{a,c\},\{b,d\}$, respectively, and let $L=K_1$.
    It remains open to find a basis of $L$ that is independent in both $K_1$ and $K_2$ efficiently, using independence oracles for $K_1$, $K_2$ and $L$, when the condition of the corollary holds, or even to verify the condition efficiently.
\end{remark}

\subsection{The matroids \texorpdfstring{$M^X$}{MX} and \texorpdfstring{$M^Y$}{MY}}

Fix $U\in\{X,Y\}$. For $i\in[k]$ let $M_{U,i}$ be the matroid on $U\sqcup(Z\times[k])$ that is a copy of $M|(U\cup Z)$ on $U\sqcup(Z\times\{i\})$, with $(z,i)$ playing the role of $z$, and in which all elements of $Z\times([k]-i)$ are loops. Let
\[
\widetilde M_U=M_{U,1}\vee\dots\vee M_{U,k},\qquad M^U=(\widetilde M_U/U)|(Z\times[k]),\qquad \K=\I(M^X)\cap\I(M^Y).
\]
Finally, recalling that $N=M|Z$, let $N^{\oplus k}$ denote the direct sum of the copies of $N$ on $Z\times\{1\},\dots,Z\times\{k\}$.

\begin{lemma}\label{lem:MU}
Let $U\in\{X,Y\}$.
\begin{enumerate}[label=(\alph*)]
\item\label{it:MU-indep} A set $R\subseteq Z\times[k]$ is independent in $M^U$ if and only if there is a partition $U=U_1\sqcup\dots\sqcup U_k$ with $U_i\cup R_i\in\I(M)$ for every $i\in[k]$.
\item\label{it:MU-quotient} $M^U$ is a quotient of $N^{\oplus k}$.
\item\label{it:MU-color} $M^U$ is $k$-colorable; in particular $\rk_{M^U}(S)\ge|S|/k$ for every $S\subseteq Z\times[k]$.
\end{enumerate}
\end{lemma}

\begin{proof}
\ref{it:MU-indep} Since $U\cup Z$ is $k$-colorable, so is $U$, and hence $U\in\I(\widetilde M_U)$. Therefore $R\in\I(M^U)$ iff $R\cup U\in\I(\widetilde M_U)$, i.e.\ iff $R\cup U=I_1\sqcup\dots\sqcup I_k$ with $I_i\in\I(M_{U,i})$. Since the elements outside $U\cup(Z\times\{i\})$ are loops of $M_{U,i}$, we have $I_i=U_i\cup(R\cap(Z\times\{i\}))$ with $U_i=I_i\cap U$, and $I_i\in\I(M_{U,i})$ iff $U_i\cup R_i\in\I(M)$.

\ref{it:MU-quotient} In $\widetilde M_U|(Z\times[k])$, every element of $Z\times\{i\}$ is a loop in all summands but the $i$-th, so $\widetilde M_U|(Z\times[k])=N^{\oplus k}$. By~\ref{it:MU-indep} applied to $R=\emptyset$, $\rk_{\widetilde M_U}(U)=|U|$. For $S\subseteq T\subseteq Z\times[k]$, submodularity of $\rk_{\widetilde M_U}$ gives
\[
\rk_{M^U}(T)-\rk_{M^U}(S)=\rk_{\widetilde M_U}(T\cup U)-\rk_{\widetilde M_U}(S\cup U)\le\rk_{\widetilde M_U}(T)-\rk_{\widetilde M_U}(S)=\rk_{N^{\oplus k}}(T)-\rk_{N^{\oplus k}}(S).
\]

\ref{it:MU-color} Fix a $k$-coloring $c:U\cup Z\to\mathbb Z_k$ of $U\cup Z$, identifying $[k]$ with $\mathbb Z_k$. For $s\in\mathbb Z_k$ let $T_s=\{(z,c(z)+s):z\in Z\}$. Taking $U_i=c^{-1}(i-s)\cap U$ in~\ref{it:MU-indep}, we get $U_i\cup(T_s)_i=c^{-1}(i-s)$, which is independent, so $T_s\in\I(M^U)$. The sets $T_0,\dots,T_{k-1}$ partition $Z\times[k]$, since $(z,j)\in T_s$ iff $s=j-c(z)$. Hence every $S\subseteq Z\times[k]$ is covered by $k$ independent sets and $|S|\le k\cdot\rk_{M^U}(S)$.
\end{proof}

By Lemma~\ref{lem:MU}\ref{it:MU-indep}, if $R\in\K$ meets every $\{z\}\times[k]$ at most once, then there are partitions $X=X_1\sqcup\dots\sqcup X_k$ and $Y=Y_1\sqcup\dots\sqcup Y_k$ such that $E_i=X_i\cup Y_i\cup R_i$ is coherently independent for every $i$: indeed $E_i\setminus Y=X_i\cup R_i$ and $E_i\setminus X=Y_i\cup R_i$.

We now bound the two quantities appearing in Corollary~\ref{cor:hall-lambda-nu} for $K_1=M^X$ and $K_2=M^Y$, restricted to the sets of the form $F\times[k]$.

\begin{proposition}\label{prop:estimates}
Let $F\subseteq Z$ and $W=F\times[k]$. Then
\[
\nu(M^X|W,M^Y|W)\ge|F|\qquad\text{and}\qquad\lambda(M^X|W,M^Y|W)\ge2|F|-k\cdot\rk_N(F).
\]
\end{proposition}

\begin{proof}
Write $P=M^X|W$ and $Q=M^Y|W$, so $|W|=k\cdot|F|$. By the matroid intersection theorem~\cite{edmonds1979intersection} and Lemma~\ref{lem:MU}\ref{it:MU-color},
\[
\nu(P,Q)=\min_{S\subseteq W}\bigl(\rk_P(S)+\rk_Q(W\setminus S)\bigr)\ge\min_{S\subseteq W}\frac{|S|+|W\setminus S|}{k}=|F|.
\]
By Lemma~\ref{lem:MU}\ref{it:MU-quotient}, $P$ and $Q$ are quotients of $N^{\oplus k}|W$, whose rank is $k\cdot\rk_N(F)$. By Lemma~\ref{lem:MU}\ref{it:MU-color}, $\rk_P(W),\rk_Q(W)\ge|W|/k=|F|$. Lemma~\ref{lem:lambda-quotient} gives $\lambda(P,Q)\ge2|F|-k\cdot\rk_N(F)$.
\end{proof}

\subsection{Proof of Theorem~\ref{thm:buffer}}

Fix $b\ge1$ and let $N^{\vee b}$ be the matroid of $b$-colorable subsets of $Z$. We need its rank on cyclic sets.

\begin{lemma}\label{lem:cyclic}
If $F\subseteq Z$ is cyclic in $N^{\vee b}$, then $\rk_{N^{\vee b}}(F)=b\cdot\rk_N(F)$.
\end{lemma}
\begin{proof}
Let $T\subseteq F$ attain the minimum in~\eqref{eq:union}, so $\rk_{N^{\vee b}}(F)=|F\setminus T|+b\cdot\rk_N(T)$. If some $e\in F\setminus T$, then the same $T$ shows $\rk_{N^{\vee b}}(F\setminus \{e\})\le|F\setminus T|-1+b\cdot\rk_N(T)=\rk_{N^{\vee b}}(F)-1$, so $e$ is a coloop of $N^{\vee b}|F$, contradicting cyclicity. Hence $T=F$.
\end{proof}

In general $\rk_{N^{\vee b}}(F)$ can be strictly smaller than $b\cdot\rk_N(F)$; the lemma is what makes the Hall demands below exact.

We now define the matroid $L$ whose bases describe the elements of $Z$ that are colored with the first $k$ colors. Let $L$ be the $k$-fold parallel extension of $(N^{\vee b})^*$, i.e.\ the matroid on $Z\times[k]$ obtained from $(N^{\vee b})^*$ by replacing every $z\in Z$ by the parallel elements $(z,1),\dots,(z,k)$. Thus $\rk_L(S)=\rk_{(N^{\vee b})^*}(\pi(S))$. The following lemma gives the two properties of $L$ used in the overview.

\begin{lemma}\label{lem:L}
\begin{enumerate}[label=(\alph*)]
\item\label{it:L-basis} Every independent set of $L$ meets every $\{z\}\times[k]$ in at most one element. If $R$ is a basis of $L$, then $Z\setminus\pi(R)$ is a maximum $b$-colorable subset of $Z$.
\item\label{it:L-flats} If $(Z\times[k])\setminus W$ is a flat of $L$, then $W=F\times[k]$ for a set $F$ cyclic in $N^{\vee b}$, and
\[
\rk_L(Z\times[k])-\rk_L((Z\times[k])\setminus W)=|F|-b\cdot\rk_N(F).
\]
\end{enumerate}
\end{lemma}
\begin{proof}
\ref{it:L-basis} The elements of $\{z\}\times[k]$ are pairwise parallel or loops, so an independent set meets $\{z\}\times[k]$ at most once, and the projection $\pi(R)$ of a basis $R$ of $L$ is a basis of $(N^{\vee b})^*$. The complement of a basis of $(N^{\vee b})^*$ is a basis of $N^{\vee b}$, i.e.\ a maximum $b$-colorable set.

\ref{it:L-flats} Flats of $L$ are of the form $G\times[k]$ with $G$ a flat of $(N^{\vee b})^*$, so $W=F\times[k]$ with $F=Z\setminus G$, which is cyclic in $N^{\vee b}$ by Lemma~\ref{lem:cyclic-flat}. By the dual rank formula,
\[
\rk_L(Z\times[k])-\rk_L((Z\times[k])\setminus W)=\rk_{(N^{\vee b})^*}(Z)-\rk_{(N^{\vee b})^*}(Z\setminus F)=|F|-\rk_{N^{\vee b}}(F),
\]
and Lemma~\ref{lem:cyclic} finishes the proof.
\end{proof}

We now combine the previous results to prove Theorem \ref{thm:buffer}.

\begin{proof}[Proof of Theorem~\ref{thm:buffer}]
We apply Corollary~\ref{cor:hall-lambda-nu} to $K_1=M^X$, $K_2=M^Y$ and the matroid $L$ on $Z\times[k]$. Let $(Z\times[k])\setminus W$ be a flat of $L$. By Lemma~\ref{lem:L}\ref{it:L-flats}, $W=F\times[k]$ for some $F\subseteq Z$, and the right-hand side in Corollary~\ref{cor:hall-lambda-nu} equals $|F|-b\cdot\rk_N(F)$. By Proposition~\ref{prop:estimates}, the left-hand side is at least $\max\{|F|/2,\ 2|F|-k\cdot\rk_N(F)\}$. If $|F|\le2b\cdot\rk_N(F)$, then $|F|/2\ge|F|-b\cdot\rk_N(F)$. Otherwise $|F|>2b\cdot\rk_N(F)\ge(k-b)\cdot\rk_N(F)$, using $3b\ge k$, so $2|F|-k\cdot\rk_N(F)\ge|F|-b\cdot\rk_N(F)$. Hence the hypothesis of Corollary~\ref{cor:hall-lambda-nu} holds.

By Corollary~\ref{cor:hall-lambda-nu}, $\K$ contains a basis $R$ of $L$. By Lemma~\ref{lem:L}\ref{it:L-basis}, $R$ meets every $\{z\}\times[k]$ at most once and $Z\setminus\pi(R)$ is a maximum $b$-colorable subset of $Z$; write $Z\setminus\pi(R)=H_1\sqcup\dots\sqcup H_b$ with $H_j\in\I(N)$. Since $R\in\I(M^X)\cap\I(M^Y)$, Lemma~\ref{lem:MU}\ref{it:MU-indep} gives partitions $X=X_1\sqcup\dots\sqcup X_k$ and $Y=Y_1\sqcup\dots\sqcup Y_k$ with $X_i\cup R_i\in\I(M)$ and $Y_i\cup R_i\in\I(M)$. The sets $E_i=X_i\cup Y_i\cup R_i$ ($i\in[k]$) and $H_j$ ($j\in[b]$) partition $E$, each $E_i$ is coherently independent since $E_i\setminus Y=X_i\cup R_i$ and $E_i\setminus X=Y_i\cup R_i$, and each $H_j$ is an independent subset of $Z$.
\end{proof}

\begin{remark}
All steps of the proof are constructive except the application of Corollary~\ref{cor:hall-lambda-nu}, whose proof reduces to 
a fixed-point 
argument. We do not know how to make this argument constructive. 
\end{remark}

\begin{remark}
The choice of $3b\ge k$ in our argument is tight in the sense that it is needed to guarantee the hypothesis of Corollary~\ref{cor:hall-lambda-nu} itself for our choice of the simplicial complex $\K$ and the matroid $L$. The following example exhibits the tightness. Let $k\ge2$ and consider the binary matroid on the following vectors of $\mathbb F_2^3$, with basis $x,y,t$: $k$ parallel copies of $x$ forming $X$, $k$ parallel copies of $y$ forming $Y$, and in $Z$ the vectors $t$, $t+x$, $t+y$, $t+x+y$ with multiplicities $\lfloor k/2\rfloor,\lceil k/2\rceil,\lceil k/2\rceil,\lfloor k/2\rfloor$. Pairing $t$ with $t+x+y$ and $t+x$ with $t+y$, and adding one copy of $x$ and one of $y$ to each pair, gives a coherent $k$-coloring. In any $k$-coloring of $X$ every class contains a copy of $x$, so $M^X$ is the direct sum of the copies of $(M/x)|Z$ on $Z\times\{1\},\dots,Z\times\{k\}$, and similarly for $M^Y$. One checks that $\K$ is the $k$-fold join of a complex whose realization is two disjoint connected graphs, so $\eta(\K)=k$. On the other hand, for $1\le b<k/3$ the set $Z$ is cyclic in $N^{\vee b}$, so $\emptyset$ is a flat of $L$ and the demand at $W=Z\times[k]$ is $|Z|-b\cdot\rk_N(Z)=2k-3b>k$.

\end{remark}

\section{Graphic matroids: hardness via rainbow spanning trees}\label{sec:hardness}
We consider the following decision problem.

\begin{problem}[Forest Decomposition Problem, $\mathsf{FDP}$]
Given a graph $G$ and $X,Y\subseteq E(G)$ such that $G-X$ and $G-Y$ are each the union of two forests, decide whether $\chi(M(G);X,Y)\le 2$.
\end{problem}

\begin{figure}[ht]
\centering
\begin{tikzpicture}[
  v/.style={circle,fill=black,inner sep=1.4pt},
  hub/.style={circle,draw=black,fill=white,inner sep=1.6pt},
  main/.style={very thick},
  Xe/.style={blue!70!black,densely dashed,thick},
  Ye/.style={red!75!black,densely dotted,very thick},
  stub/.style={gray,thin},
  lab/.style={font=\footnotesize}]
\begin{scope}
  \node[v,label={[lab]above right:$z_{u,e}$}]   (ue) at (1,2.2) {};
  \node[v,label={[lab]above left:$z_{v,e}$}]   (ve) at (4,2.2) {};
  \node[v,label={[lab]below right:$z_{u',f}$}]  (uf) at (1,0)   {};
  \node[v,label={[lab]below left:$z_{v',f}$}]  (vf) at (4,0)   {};
  \node[hub,label={[lab]left:$c_u$}]      (cu)  at (-0.6,3.2) {};
  \node[hub,label={[lab]right:$c_v$}]     (cv)  at (5.6,3.2)  {};
  \node[hub,label={[lab]left:$c_{u'}$}]   (cu') at (-0.6,-1)  {};
  \node[hub,label={[lab]right:$c_{v'}$}]  (cv') at (5.6,-1)   {};
  \draw[main] (ue) -- node[lab,above]{$m_e$} (ve);
  \draw[main] (uf) -- node[lab,below]{$m_f$} (vf);
  \foreach \a/\b in {cu/ue,cv/ve,cu'/uf,cv'/vf}{
    \draw[Ye] (\a) to[bend left=14] (\b);
    \draw[Ye] (\a) to[bend right=14] (\b);}
  \foreach \a/\b in {ue/uf,ve/vf}{
    \draw[Xe] (\a) to[bend left=14] (\b);
    \draw[Xe] (\a) to[bend right=14] (\b);}
  \foreach \h/\ang in {cu/80,cu/120,cv/60,cv/100,cu'/240,cu'/280,cv'/260,cv'/300}{
    \draw[stub] (\h) -- ++(\ang:0.55);}
\end{scope}
\begin{scope}[xshift=7.4cm,yshift=1.9cm]
  \draw[main] (0,0)--(0.6,0);     \node[lab,anchor=west] at (0.7,0) {edge $m_e$};
  \draw[Xe] (0,-0.5)--(0.6,-0.5); \node[lab,anchor=west] at (0.7,-0.5) {edge of $X$};
  \draw[Ye] (0,-1.0)--(0.6,-1.0); \node[lab,anchor=west] at (0.7,-1.0) {edge of $Y$};
  \draw[stub] (0,-1.5)--(0.6,-1.5); \node[lab,anchor=west] at (0.7,-1.5) {further edges of $Y$};
\end{scope}
\end{tikzpicture}
\caption{The part of the construction in Section~\ref{sec:hardness} belonging to a color class $\{e,f\}$ of $H$, where $e=uv$, $f=u'v'$. The hubs $c_u$ have further parallel pairs of $Y$-edges to the vertices $z_{u,e'}$ of the other edges $e'$ at $u$ (gray).}
\label{fig:hardness}
\end{figure}
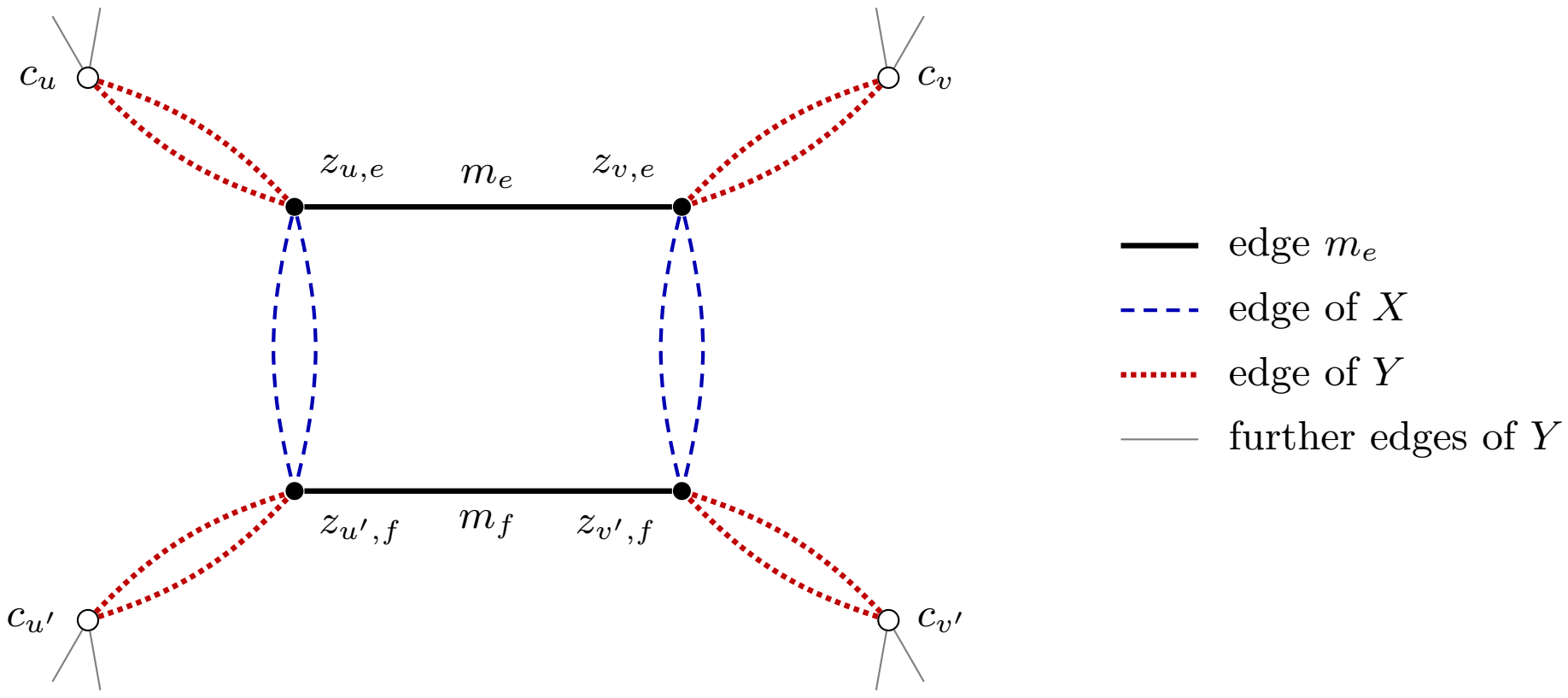

We show that $\mathsf{FDP}$ is NP-complete; Theorem~\ref{thm:hardness} follows.

\begin{theorem}\label{thm:fdp}
$\mathsf{FDP}$ is NP-complete.
\end{theorem}
\begin{proof}
We prove by reduction from \emph{Rainbow Spanning Tree Packing}: given a graph $H=(U,F)$ whose edge set is the disjoint union of two spanning trees, and an edge-coloring of $H$ in which every color class has exactly two edges, decide whether $F$ can be partitioned into two rainbow spanning trees. This problem is NP-complete by Bérczi, Csáji, and Király~\cite{berczi2023complexity}.

Let $H=(U,F)$, together with an edge-coloring as above, be an instance of rainbow spanning tree packing. 
 For every incidence $(u,e)$ with $u\in U$, $e\in F$, $u\in e$, create a vertex $z_{u,e}$, and for every $e=uv\in F$ a new edge $m_e=z_{u,e}z_{v,e}$. For every $u\in U$ create a vertex $c_u$ and join it to each $z_{u,e}$ by two parallel edges; these edges form $Y$. For every color class $\{e,f\}$ with $e=uv$ and $f=u'v'$, fix a bijection $u\mapsto u'$, $v\mapsto v'$ between the ends and join $z_{u,e}$ to $z_{u',f}$ and $z_{v,e}$ to $z_{v',f}$ by two parallel edges each; these edges form $X$. Let $G$ be the resulting graph, see Figure \ref{fig:hardness}.
 We claim that $\chi(M(G);X,Y)\le2$ if and only if $F$ partitions into two rainbow spanning trees of $H$.

For the only if direction, let $E_1\sqcup E_2$ be a coherent $2$-coloring. Each parallel pair in $Y$ is split between $E_1$ and $E_2$, since otherwise it forms a $2$-cycle in some $E_i\setminus X$; likewise each parallel pair in $X$ is split. Let $S_i=\{e\in F:m_e\in E_i\}$. Contracting the $Y$-edge of each pair that lies in $E_i$ identifies all $z_{u,e}$ with $c_u$, turning $E_i\setminus X$ into $H[S_i]$; so $S_i$ is a forest.
Contracting the $X$-edge of each pair that lies in $E_i$ turns $E_i\setminus Y$ into a disjoint union of color classes, which is acyclic exactly when $S_i$ contains at most one edge of each color class; so $S_i$ is rainbow.
As $|F|=2(|U|-1)$, both forests $S_1,S_2$ are spanning trees.

Conversely, given rainbow spanning trees $F=T_1\sqcup T_2$, put $m_e$ into $E_i$ for $e\in T_i$ and split every parallel pair; the same contractions show that the result is a coherent $2$-coloring. The hypotheses of $\mathsf{FDP}$ hold: for $G-X$, use the same assignment with the given (not necessarily rainbow) decomposition $F=T_1\sqcup T_2$; for $G-Y$, put the edges $m_e$ and $m_f$ of each color class $\{e,f\}$ into different forests and split every parallel pair.
\end{proof}

Theorem~\ref{thm:fdp} proves Theorem~\ref{thm:hardness}.
We next use the reduction to show that, already for graphic matroids, $k$ colors do not always suffice: there is a graphic matroid $M$ with subsets $X,Y$ such that $E\setminus X$ and $E\setminus Y$ are $2$-colorable but $\chi(M;X,Y)=3$.

\begin{corollary}\label{cor:k4}
There exist a graph $G$ and $X,Y\subseteq E(G)$ such that $G-X$ and $G-Y$ are each the union of two forests, but $\chi(M(G);X,Y)=3$.
\end{corollary}
\begin{proof}
Color the edges of $K_4$ so that opposite edges get the same color. Then $K_4$ is the union of two spanning trees, but it has no partition into two rainbow spanning trees: the rainbow spanning trees are exactly the four stars, and the complement of a star is a triangle. Applying the construction in the proof of Theorem \ref{thm:fdp} to this instance gives a graph $G$ with $16$ vertices and $42$ edges as required, by Theorem~\ref{thm:fdp}; and $\chi(M(G);X,Y)\le3$ by Theorem~\ref{thm:threehalves}.
\end{proof}

Finally, we note that the reduction also works when $X$ and $Y$ are required to be independent.

\begin{remark}\label{rem:forests}
In the construction, $X$ and $Y$ consist of parallel pairs. The reduction can be modified so that $X$ and $Y$ are forests. Replace each parallel pair with label $L\in\{X,Y\}$ between vertices $a$ and $b$ by a copy of $K_4$ on $\{a,b,p,q\}$ with new vertices $p,q$, in which the three edges at $a$ are put into $L$. In a coherent $2$-coloring each class meets such a copy in a spanning tree of it, which plays the role of the surviving edge of the parallel pair, while after deleting $L$ the copy leaves a pendant triangle at $b$. Hence $\mathsf{FDP}$ remains NP-complete when $X$ and $Y$ are required to be forests, and the colored $K_4$ gives such an instance with $52$ vertices and $114$ edges and $\chi(M(G);X,Y)=3$.
\end{remark}

\section{Graphic matroids with singleton \texorpdfstring{$X$}{X} and \texorpdfstring{$Y$}{Y} and \texorpdfstring{$k=2$}{k=2}}\label{sec:graphic}

We prove Theorem~\ref{thm:graphic} in this section. Let $G=(V,E)$ be a graph with edges $x, y\in E$ such that $G-x$ and $G-y$ are both the union of two forests and let $M=M(G)$. We write $\ii(U)=\ii_E(U)$ for the number of edges spanned by $U\subseteq V$ and $\dd(P,Q)$ for the number of edges between disjoint $P,Q\subseteq V$.

The graph $G$ is a \emph{$(2,2)$-circuit} if it has no isolated vertices and $E$ is a circuit of $M^{\vee2}$, that is, $E$ is not the union of two forests but $E\setminus\{e\}$ is for every $e\in E$. By Nash-Williams' theorem, this holds if and only if $G$ has no isolated vertices, $|E|=2|V|-1$, and $\ii(U)\le2(|U|-1)$ for every nonempty $U\subsetneq V$. For a $(2,2)$-circuit $G$, we call a nonempty set $U\subsetneq V$ with $\ii(U)=2(|U|-1)$ \emph{tight}.

\paragraph{Overview.}
The hypothesis of Theorem~\ref{thm:graphic} says that $E\setminus \{x\}$ and $E\setminus \{y\}$ are independent in $M^{\vee2}$; it implies that $G$ has no loops. We use induction on $|E|$. If $E\in\I(M^{\vee2})$, any partition of $E$ into two forests is a coherent $2$-coloring. Otherwise $E$ has nullity exactly $1$ in $M^{\vee2}$, so it contains a unique circuit $C$ of $M^{\vee2}$, and $x,y\in C$ since $E\setminus \{x\}$ and $E\setminus \{y\}$ are independent. 
If $C\neq E$, then we show that it suffices to prove the existence of a coherent coloring of $C$ (Section \ref{sec:graphic-reduce}). If $C=E$, then $G$ is a $(2,2)$-circuit, up to isolated vertices. In this case we choose a vertex $v$ of degree $3$ and replace two of its edges by a single new edge (Section~\ref{sec:graphic-split}). The main step, Lemma~\ref{lem:good-split}, shows that $v$ and the new edge can be chosen so that the smaller graph again satisfies the hypothesis of Theorem~\ref{thm:graphic}, and a coherent $2$-coloring of the smaller graph can be lifted back to $G$. Section~\ref{sec:graphic-props} collects the properties of $(2,2)$-circuits used in these steps. All steps can be carried out in polynomial time, so the proof also gives a polynomial-time algorithm that finds a coherent $2$-coloring.

Extending our approach to $k=3$ presents certain technical challenges.
For $k=3$, it is possible to reduce to a $(3,3)$-circuit and show the existence of a vertex $v$ of degree at most $5$. However, it is unclear how to show the existence of an appropriate splitting off so that a coherent coloring after splitting off can be extended to a coherent coloring of the original instance. 

\subsection{Properties of \texorpdfstring{$(2,2)$}{(2,2)}-circuits}\label{sec:graphic-props}

We start with the structure of a coherent $2$-coloring of a circuit $C$ of $M^{\vee2}$. The first lemma shows that if $x$ and $y$ are in $C$, then they must be in the same class of any coherent $2$-coloring of $C$.

\begin{lemma}\label{lem:circuit-shape}
Let $C$ be a circuit of $M^{\vee2}$ with $x,y\in C$, and let $C=C_1\sqcup C_2$ be a coherent $2$-coloring of $C$. Then $x$ and $y$ lie in the same class, say $C_1$, and $C_1\setminus \{x\}$, $C_1\setminus \{y\}$ and $C_2$ are spanning trees of $V(C)$.
\end{lemma}
\begin{proof}
If $x\in C_1$ and $y\in C_2$, then $C_1=C_1\setminus \{y\}$ and $C_2=C_2\setminus \{x\}$ are forests, contradicting $C\notin\I(M^{\vee2})$. So $x,y\in C_1$, and $C_1\setminus \{x\}$, $C_1\setminus \{y\}$, $C_2$ are forests on $V(C)$. Since $|C|=2|V(C)|-1$, each has $|V(C)|-1$ edges.
\end{proof}

The next lemma collects the properties of $(2,2)$-circuits that will be used later.

\begin{lemma}\label{lem:circuit-facts}
Let $G$ be a $(2,2)$-circuit with $|V|\ge 3$.
\begin{enumerate}[label=(\alph*)]
\item\label{it:facts-deg} Every vertex has degree at least $3$, and at least two vertices have degree exactly $3$.
\item\label{it:facts-xy} Some vertex of degree $3$ is incident to at most one of $x$ and $y$.
\item\label{it:facts-uncross} If $U,U'$ are tight, $U\cap U'\neq\emptyset$ and $U\cup U'\neq V$, then $U\cap U'$ and $U\cup U'$ are tight.
\item\label{it:facts-deg3} If $\deg(v)=3$, then $V\setminus \{v\}$ is tight, and no tight set $U\subsetneq V\setminus \{v\}$ contains all neighbors of $v$.
\end{enumerate}
\end{lemma}
\begin{proof}
\ref{it:facts-deg} For every $v$, $\ii(V\setminus \{v\})=|E|-\deg(v)\le 2|V|-4$ gives $\deg(v)\ge3$. The average degree is $4-2/|V|$, so at least two vertices have degree $3$.

\ref{it:facts-xy} A vertex incident to both $x$ and $y$ is a common end of them. By~\ref{it:facts-deg} there is at least one other vertex $w$ with degree $3$, and we are done unless $x$ and $y$ are parallel with ends $u,w$ of degree $3$. Then $S=V\setminus\{u,w\}$ is nonempty and $\ii(S)=|E|-4=2|V|-5>2(|S|-1)$, a contradiction.

\ref{it:facts-uncross} The function $\ii$ is supermodular, so $2(|U|-1)+2(|U'|-1)=\ii(U)+\ii(U')\le\ii(U\cap U')+\ii(U\cup U')\le 2(|U\cap U'|-1)+2(|U\cup U'|-1)=2(|U|-1)+2(|U'|-1)$, and equality holds throughout.

\ref{it:facts-deg3} $\ii(V\setminus \{v\})=2|V|-4$. If a tight $U\subsetneq V\setminus \{v\}$ contained all neighbors of $v$, then $\ii(U\cup\{v\})=2|U|+1>2(|U\cup\{v\}|-1)$ with $U\cup\{v\}\neq V$.
\end{proof}

Finally, we use the following identity for tight sets.
\begin{lemma}\label{lem:cross}
Let $O,P,Q\subseteq V$ be pairwise disjoint, where $O$ may be empty. If $O\cup P$, $O\cup Q$ and $O\cup P\cup Q$ are tight, then
\begin{equation}\label{eq:cross}
\dd(P,Q)=\ii(O)-2(|O|-1).
\end{equation}
\end{lemma}

\begin{proof}
Every edge spanned by $O\cup P\cup Q$ is spanned by $O\cup P$, or by $O\cup Q$, or joins $P$ and $Q$. These three cases are disjoint except for the edges spanned by $O$, which are counted in both of the first two. Hence
\[
\ii(O\cup P\cup Q)=\ii(O\cup P)+\ii(O\cup Q)-\ii(O)+\dd(P,Q).
\]
The three sets in the hypothesis are tight, so
\[
\dd(P,Q)=2(|O|+|P|+|Q|-1)-2(|O|+|P|-1)-2(|O|+|Q|-1)+\ii(O)=\ii(O)-2(|O|-1).\qedhere
\]
\end{proof}

\subsection{Reduction to \texorpdfstring{$(2,2)$}{(2,2)}-circuits}\label{sec:graphic-reduce}

The following lemma shows that a coherent $2$-coloring of the circuit $C$ extends to one of $E$, and conversely.

\begin{lemma}\label{lem:reduce}
If $C\subsetneq E$ is a circuit of $M^{\vee2}$ with $x,y\in C$, then every coherent $2$-coloring of $C$ extends to a coherent $2$-coloring of $E$. Moreover, if $C$ has no coherent $2$-coloring, then neither does $E$.
\end{lemma}

\begin{proof}
For the second statement, note that the restriction of a coherent $2$-coloring of $E$ to $C$ is a coherent $2$-coloring of $C$, since subsets of forests are forests. For the first statement, let $D=E\setminus C$ and let $C=C_1\sqcup C_2$ be as in Lemma~\ref{lem:circuit-shape}. We look for $D=D_1\sqcup D_2$ such that $E_i=C_i\cup D_i$ is a coherent $2$-coloring, i.e.\ such that $(C_1\setminus \{x\})\cup D_1$, $(C_1\setminus \{y\})\cup D_1$ and $C_2\cup D_2$ are forests.

No edge of $D$ has both ends in $V(C)$: otherwise $\ii(V(C))\ge 2|V(C)|$, so $E[V(C)]$ would have nullity at least $2$ in $M^{\vee2}$, and so would $E$. Each of $T\in\{C_1\setminus \{x\},\,C_1\setminus \{y\},\,C_2\}$ is a spanning tree of $V(C)$, so $T\cup D'$ is a forest iff $D'$ is a forest in the graph $G_D$ obtained from $(V,D)$ by contracting $V(C)$ into a single vertex $v^*$; this graph does not depend on $T$. So it suffices to show that $D$ is the union of two forests of $G_D$, and we verify Nash-Williams' condition for every nonempty $U\subseteq V(G_D)$.

If $v^*\notin U$, then $E[U]$ does not contain $C$, hence is independent in $M^{\vee2}$, and $\ii_D(U)=\ii(U)\le 2(|U|-1)$. If $U=W\cup\{v^*\}$, then $E[V(C)\cup W]$ contains $C$ and thus has nullity exactly $1$; hence $\ii(V(C)\cup W)\le 2(|V(C)|+|W|-1)+1$ and
\[
\ii_D(U)=\ii(V(C)\cup W)-|C|\le 2(|V(C)|+|W|)-1-(2|V(C)|-1)=2(|U|-1).\qedhere
\]
\end{proof}

This reduces Theorem~\ref{thm:graphic} to $(2,2)$-circuits. If $E\notin\I(M^{\vee2})$, let $C$ be the unique circuit of $M^{\vee2}$ in $E$; it contains $x$ and $y$, and it can be found in polynomial time by submodular function minimization. If $C\subsetneq E$, then by Lemma~\ref{lem:reduce} it suffices to find a coherent $2$-coloring of $C$. Otherwise $C=E$, and after deleting isolated vertices, $G$ is a $(2,2)$-circuit.

\subsection{Splitting off a vertex of degree three}\label{sec:graphic-split}
\begin{figure}[ht]
\centering
\begin{tikzpicture}[
  v/.style={circle,fill=black,inner sep=1.5pt},
  lab/.style={font=\footnotesize}]
  \begin{scope}
    \draw[gray!60,dashed,rounded corners=8pt] (-2.0,-0.9) rectangle (2.0,0.5);
    \node[v,label={[lab]below:$p$}] (p) at (-1.3,0) {};
    \node[v,label={[lab]below:$r$}] (r) at (0,0) {};
    \node[v,label={[lab]below:$q$}] (q) at (1.3,0) {};
    \node[v,label={[lab]above:$v$}] (v) at (0,1.5) {};
    \draw[thick] (v)--(p) (v)--(q);
    \draw[thick,densely dashed] (v)--(r);
    \node[lab] at (0,-1.35) {$G$};
  \end{scope}
  \draw[->,thick] (2.5,0.3)--(3.5,0.3);
  \begin{scope}[xshift=6cm]
    \draw[gray!60,dashed,rounded corners=8pt] (-2.0,-0.9) rectangle (2.0,0.5);
    \node[v,label={[lab]below:$p$}] (p) at (-1.3,0) {};
    \node[v,label={[lab]below:$r$}] (r) at (0,0) {};
    \node[v,label={[lab]below:$q$}] (q) at (1.3,0) {};
    \draw[thick] (p) to[bend left=40] node[lab,above]{$f$} (q);
    \node[lab] at (0,-1.35) {$G'$};
  \end{scope}
\end{tikzpicture}
\caption{Splitting off a vertex $v$ of degree $3$ via $pq$: the vertex $v$ and its three edges $vp,vq,vr$ are deleted, and a new edge $f=pq$ is added. The dashed box is the rest of the graph.}
\label{fig:splitting}
\end{figure}
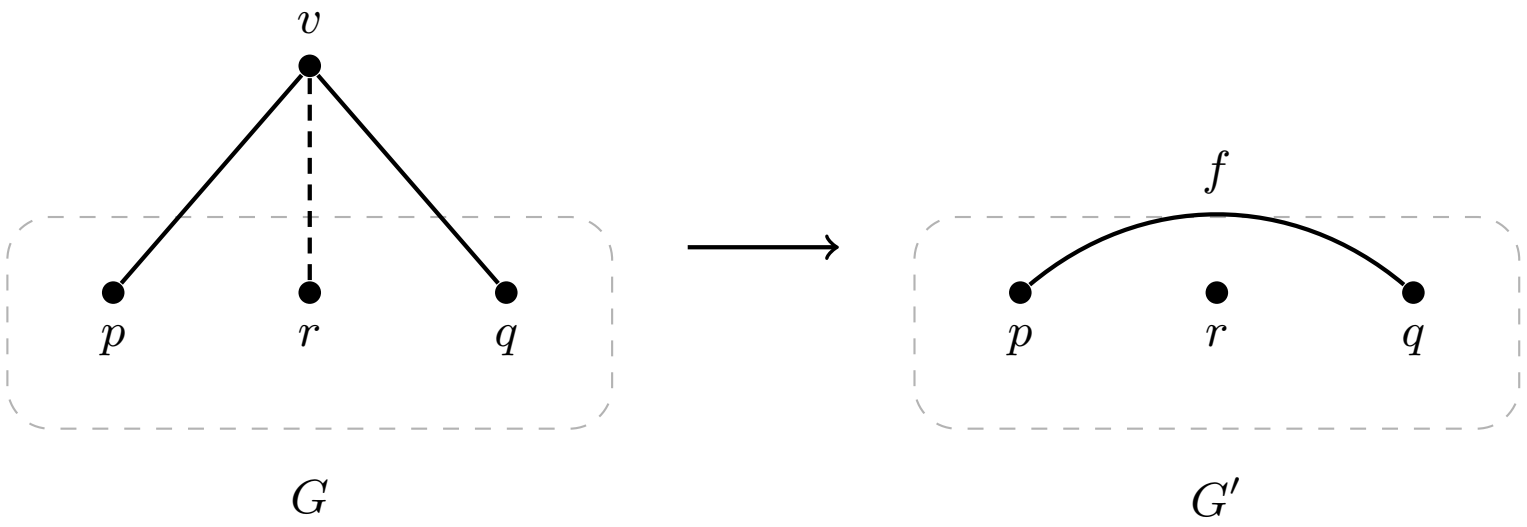

In this subsection $G=(V,E)$ is a $(2,2)$-circuit with $|V|\ge3$. Let $v$ be a vertex of degree $3$, let $vp$ and $vq$ be two edges at $v$ with $p\neq q$, and let $vr$ be the third edge. \emph{Splitting off} $v$ via $pq$ means deleting $v$ and adding a new edge $f=pq$; we denote the resulting graph by $G'=(V',E')$; see Figure~\ref{fig:splitting}. Then $|E'|=|E|-2=2|V'|-1$.

Whether the graph obtained by splitting off $v$ again satisfies the hypothesis of Theorem~\ref{thm:graphic} is governed by tight sets of $G$, as follows.

\begin{lemma}\label{lem:violation}
Let $v$ be a vertex of degree $3$ with edges $vp,vq,vr$, where $p\neq q$, and let $G'=(V',E')$ be obtained by splitting off $v$ via $pq$. Let $e\in E'$. Then $E'\setminus \{e\}\notin\I(M(G')^{\vee2})$ if and only if there is a tight set $U\subsetneq V\setminus \{v\}$ of $G$ with $p,q\in U$, $r\notin U$ and $e\not\subseteq U$.
\end{lemma}
\begin{proof}
For $U\subseteq V\setminus \{v\}$ we have $\ii_{E'\setminus \{e\}}(U)=\ii(U)+\mathds{1}[p,q\in U]-\mathds{1}[e\subseteq U]$. Since $\ii(U)\le2(|U|-1)$, this exceeds $2(|U|-1)$ iff $U$ is tight, $p,q\in U$ and $e\not\subseteq U$. As $e\subseteq V\setminus \{v\}$, such a $U$ is a proper subset of $V\setminus \{v\}$, and by Lemma~\ref{lem:circuit-facts}\ref{it:facts-deg3} it does not contain $r$.
\end{proof}

In the induction, we may assume that $v$ has three distinct neighbors: otherwise they are $a,a,b$ for some $a\neq b$ (as $\ii(\{v,a\})\le2$), so $r\in\{p,q\}$ for every splitting of $v$, and by Lemma~\ref{lem:violation} every graph $G'=(V',E')$ obtained by splitting off $v$ has $E'\setminus\{e\}\in\I(M(G')^{\vee2})$ for all $e\in E'$.

If the neighbors of $v$ are $a,b,c$, we write $G_{pq}$ for the graph obtained by splitting off $v$ via $pq$, where $p,q\in\{a,b,c\}$ are distinct. The following lemma guarantees that at least one of these three graphs is good for the induction.

\begin{lemma}\label{lem:good-split}
Let $G$ be a $(2,2)$-circuit with $|V|\ge3$, let $v$ be a vertex of degree $3$ with distinct neighbors $a,b,c$, and for distinct $p,q\in\{a,b,c\}$ let $E'$ denote the edge set of $G_{pq}$.
\begin{enumerate}[label=(\roman*)]
\item\label{it:split-none} If $v$ is incident to neither $x$ nor $y$, then for some $\{p,q\}\subseteq\{a,b,c\}$ both $E'\setminus \{x\}$ and $E'\setminus \{y\}$ are independent in $M(G_{pq})^{\vee2}$.
\item\label{it:split-x} If $x=va$ and $y$ is not incident to $v$, then for some $q\in\{b,c\}$, both $E'\setminus \{f\}$ and $E'\setminus \{y\}$ are independent in $M(G_{aq})^{\vee2}$, where $f=aq$ is the new edge.
\end{enumerate}
\end{lemma}

\begin{proof}
\ref{it:split-none} Suppose that all three splittings fail. By Lemma~\ref{lem:violation} there are tight sets $U_{ab},U_{ac},U_{bc}\subsetneq V\setminus \{v\}$ with $a,b\in U_{ab}\not\ni c$, $a,c\in U_{ac}\not\ni b$, $b,c\in U_{bc}\not\ni a$, each missing an end of $x$ or of $y$.

\begin{claim}\label{cl:1}
    Any two of $U_{ab},U_{ac},U_{bc}$ cover $V\setminus \{v\}$.
\end{claim}
\begin{claimproof}
    If $U_{ab}\cup U_{ac}\neq V\setminus \{v\}$, then by Lemma~\ref{lem:circuit-facts}\ref{it:facts-uncross} (the sets meet in $a$) it is a tight proper subset of $V\setminus \{v\}$ containing $a,b,c$, contradicting Lemma~\ref{lem:circuit-facts}\ref{it:facts-deg3}. The other pairs are symmetric.
\end{claimproof}

By Claim~\ref{cl:1}, every vertex of $V\setminus \{v\}$ lies in at least two of the three sets, so $V\setminus \{v\}$ is partitioned into $O=U_{ab}\cap U_{ac}\cap U_{bc}$ and
\[
P_a=(U_{ab}\cap U_{ac})\setminus U_{bc}\ni a,\quad P_b=(U_{ab}\cap U_{bc})\setminus U_{ac}\ni b,\quad P_c=(U_{ac}\cap U_{bc})\setminus U_{ab}\ni c,
\]
with $U_{ab}=O\cup P_a\cup P_b$, $U_{ac}=O\cup P_a\cup P_c$, $U_{bc}=O\cup P_b\cup P_c$; see Figure \ref{fig:uncrossing}.

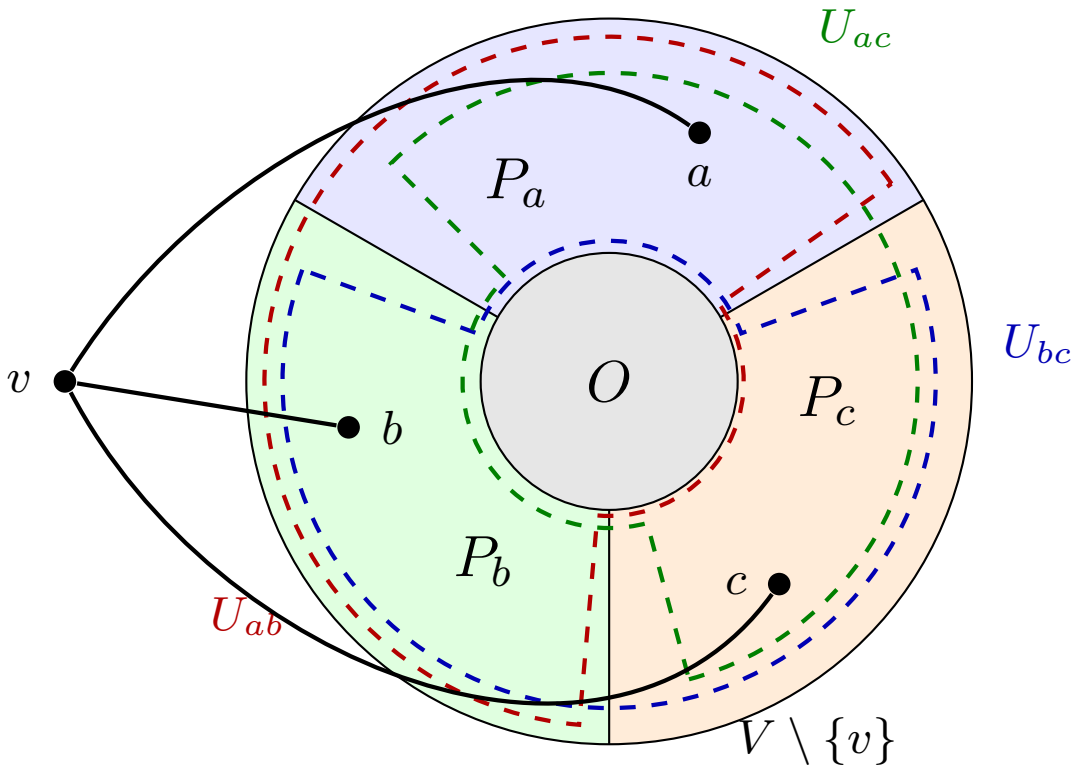
\begin{figure}[t]
\centering
\begin{tikzpicture}[
  v/.style={circle,fill=black,inner sep=1.5pt},
  lab/.style={font=\footnotesize}]
  \def\rO{0.85}\def\R{2.4}
  \fill[blue!10]  (0,0) -- (30:\R) arc (30:150:\R) -- cycle;
  \fill[green!12] (0,0) -- (150:\R) arc (150:270:\R) -- cycle;
  \fill[orange!15](0,0) -- (270:\R) arc (270:390:\R) -- cycle;
  \fill[gray!20] (0,0) circle (\rO);
  \draw (0,0) circle (\R);
  \draw (0,0) circle (\rO);
  \foreach \t in {30,150,270}{\draw (\t:\rO) -- (\t:\R);}
  \node at (0,0) {$O$};
  \node at (115:1.45) {$P_a$};
  \node at (235:1.45) {$P_b$};
  \node at (355:1.45) {$P_c$};
  \node[lab] at (300:2.75) {$V\setminus \{v\}$};
  \foreach \lo/\hi/\d/\e/\col/\name/\lang in
     {30/270/0.12/5/red!70!black/U_{ab}/250,
      150/390/0.24/10/blue!70!black/U_{bc}/10,
      -90/150/0.36/15/green!50!black/U_{ac}/130}{
    \pgfmathsetmacro{\a}{\lo+\e}\pgfmathsetmacro{\b}{\hi-\e}
    \pgfmathsetmacro{\rin}{\rO+\d/3}\pgfmathsetmacro{\rout}{\R-\d}
    \draw[\col,thick,dashed]
      (\a:\rout) arc (\a:\b:\rout) -- (\b:\rin) arc (\b:\a+360:\rin) -- cycle;
  }
  \node[red!70!black,lab]   at (213:2.85) {$U_{ab}$};
  \node[blue!70!black,lab]  at (5:2.85)  {$U_{bc}$};
  \node[green!50!black,lab] at (55:2.85) {$U_{ac}$};
  \node[v,label={[lab]below:$a$}] (a) at (70:1.75) {};
  \node[v,label={[lab]right:$b$}] (b) at (190:1.75) {};
  \node[v,label={[lab]left:$c$}]  (c) at (310:1.75) {};
  \node[v,label={[lab]left:$v$}]  (v) at (-3.6,0) {};
  \draw[thick] (v) .. controls (-2.6,1.6) and (-0.6,2.5) .. (a);
  \draw[thick] (v) -- (b);
  \draw[thick] (v) .. controls (-2.6,-1.9) and (0.0,-2.9) .. (c);
\end{tikzpicture}
\caption{The situation in the proof of Lemma~\ref{lem:good-split}(i), assuming all three splittings fail. Each tight set $U_{pq}$ contains the two neighbors $p,q$ of $v$ and misses the third one; any two of them cover $V\setminus \{v\}$, so $V\setminus \{v\}$ is partitioned into $O=U_{ab}\cap U_{ac}\cap U_{bc}$ and the three sets $P_a,P_b,P_c$, with $U_{ab}=O\cup P_a\cup P_b$, $U_{ac}=O\cup P_a\cup P_c$ and $U_{bc}=O\cup P_b\cup P_c$. Claim~2 shows that there are no edges between $P_a$, $P_b$ and $P_c$.}
\label{fig:uncrossing}
\end{figure}

\begin{claim}\label{cl:2}
    There are no edges between $P_a,P_b,P_c$.
\end{claim}
\begin{claimproof}
    By Lemma~\ref{lem:circuit-facts}\ref{it:facts-uncross} applied to pairs of $U_{ab},U_{ac},U_{bc}$ (their union is $V\setminus \{v\}\neq V$), the sets $O\cup P_a$, $O\cup P_b$, $O\cup P_c$ are tight. Let $s=\ii(O)-2(|O|-1)$. Applying~\eqref{eq:cross} to $O,P_a,P_b$ (using that $U_{ab}$ is tight) gives $\dd(P_a,P_b)=s$, and similarly $\dd(P_a,P_c)=\dd(P_b,P_c)=s$. Applying~\eqref{eq:cross} to $O$, $P_a$ and $P_b\cup P_c$ (using that $O\cup P_a$, $U_{bc}$ and $V\setminus \{v\}$ are tight) gives $\dd(P_a,P_b)+\dd(P_a,P_c)=s$. Hence $2s=s$, so $s=0$.
\end{claimproof}
    
By Claim~\ref{cl:2}, each of $x,y$ has its ends in $O$ and in at most one of $P_a,P_b,P_c$, so together they meet at most two of them. Without loss of generality, suppose that $P_a$ contains no end of $x$ or $y$. Then $x,y\subseteq O\cup P_b\cup P_c=U_{bc}$, contradicting that $U_{bc}$ misses an end of $x$ or $y$.

\ref{it:split-x} The set $E'\setminus \{f\}$ equals $E[V\setminus \{v\}]$, which is independent. Suppose $E'\setminus \{y\}$ is dependent for both $q=b$ and $q=c$. By Lemma~\ref{lem:violation} there are tight sets $U_1\ni a,b$ and $U_2\ni a,c$ with $c\notin U_1$, $b\notin U_2$, $y\not\subseteq U_1$ and $y\not\subseteq U_2$. As in Claim~\ref{cl:1}, $U_1\cup U_2=V\setminus \{v\}$, and $O=U_1\cap U_2\ni a$ is tight. Applying~\eqref{eq:cross} to $O$, $U_1\setminus U_2$, $U_2\setminus U_1$ gives $\dd(U_1\setminus U_2,U_2\setminus U_1)=\ii(O)-2(|O|-1)=0$. But $y$ has an end outside $U_1$, hence in $U_2\setminus U_1$, and an end outside $U_2$, hence in $U_1\setminus U_2$, a contradiction.
\end{proof}

We can now complete the induction. The remaining ingredient is to lift a coherent $2$-coloring of the graph obtained by splitting back to $G$.

\begin{proof}[Proof of Theorem~\ref{thm:graphic}]
We use induction on $|E|$. If $E\in\I(M^{\vee2})$, any partition of $E$ into two forests is a coherent $2$-coloring. Otherwise, by Section~\ref{sec:graphic-reduce} and induction, we may assume that $G$ is a $(2,2)$-circuit. If $|V|=2$, then $G$ consists of three parallel edges and $\{x,y\}\sqcup(E\setminus\{x,y\})$ is a coherent $2$-coloring, so we may assume that $|V|\ge3$. By Lemma~\ref{lem:circuit-facts}\ref{it:facts-xy}, there is a vertex of degree $3$ incident to at most one of $x$ and $y$; let $v$ be such a vertex. Without loss of generality, either $v$ is incident to neither $x$ nor $y$, or $x$ is incident to $v$ and $y$ is not.

If the neighbors of $v$ are not distinct, let $G'$ be obtained by splitting off $v$ via $pq$, where, in the case that $x$ is incident to $v$, the edges $vp,vq$ are chosen so that $x=vp$. As noted after Lemma~\ref{lem:violation}, $E'\setminus\{e\}$ is independent in $M(G')^{\vee2}$ for every $e\in E'$. If the neighbors of $v$ are distinct, let $G'$ be the graph given by Lemma~\ref{lem:good-split}: in case~\ref{it:split-none} $G'=G_{pq}$, and in case~\ref{it:split-x} $G'=G_{aq}$ with $p=a$, so that again $x=vp$.

In both cases, let $f=pq$ be the new edge, let $x'=x$ if $v$ is not incident to $x$ and $x'=f$ otherwise, and let $y'=y$. Then $E'\setminus \{x'\}$ and $E'\setminus \{y'\}$ are independent in $M(G')^{\vee2}$, and $|E'|<|E|$, so by induction $G'$ has a coherent $2$-coloring $E'_1\sqcup E'_2$ with respect to $\{x'\},\{y'\}$. We may assume $f\in E'_1$. Let
\[
E_1=(E'_1\setminus \{f\})\cup\{vp,vq\},\qquad E_2=E'_2\cup\{vr\}.
\]
Let $z\in\{x,y\}$ and let $z'$ be the corresponding edge of $G'$. If $f\neq z'$, then $E_1\setminus \{z\}$ arises from the forest $E'_1\setminus \{z'\}$ by subdividing the edge $f$ with the new vertex $v$. If $f=z'$, then $z=x=vp$ and $E_1\setminus \{z\}$ arises from the forest $E'_1\setminus \{f\}$ by attaching $v$ as a leaf at $q$. In both cases $E_2\setminus \{z\}$ arises from the forest $E'_2\setminus \{z'\}$ by attaching $v$ as a leaf at $r$. So $E_1\sqcup E_2$ is a coherent $2$-coloring of $G$.
\end{proof}

\section{Conclusion}\label{sec:open}

We studied the problem of finding a coherent coloring of a matroid $M$, assuming that $E\setminus X$ and $E\setminus Y$ are both $k$-colorable. We proved that a coherent coloring with at most $\lceil 3k/2\rceil$ colors can be found in polynomial time, while one with at most $\lceil 4k/3\rceil$ colors always exists. Our binary example shows that $k$ colors need not suffice, even for $k=2$ and $|X|=|Y|=1$. Although these bounds improve on those known for arbitrary pairs of matroids, the conjectured bound of $k+1$ remains open for $k\geq 4$. Our results also leave questions about polynomial-time algorithms and the role of the underlying matroid class, particularly in view of the hardness result and the positive result for graphic matroids with singleton $X,Y$. We conclude with several open problems.

\begin{enumerate}[leftmargin=*,itemsep=0em]
\item \emph{\textbf{The $k+1$ bound.}} Does $\chi(M;X,Y)\le k+1$ hold whenever $E\setminus X$ and $E\setminus Y$ are both $k$-colorable in $M$? By Theorem~\ref{thm:fourthirds}, this holds for $k\le3$. The first open case is $k=4$, where Theorems~\ref{thm:threehalves} and~\ref{thm:fourthirds} both give an upper bound of $6$. The conjecture of Aharoni, Berger, and Ziv~\cite{aharoni2012edge} would imply a positive answer.
\item \emph{\textbf{Algorithms.}} Theorem~\ref{thm:fourthirds} guarantees a coherent coloring with at most $\lceil4k/3\rceil$ colors, but its proof is not algorithmic. Can such a coloring be found in polynomial time? On the hardness side, Theorem~\ref{thm:fdp} implies that approximating $\chi(M(G);X,Y)$ within a factor smaller than $3/2$ is NP-hard, even when $G-X$ and $G-Y$ are each unions of two forests. Can one prove stronger hardness of approximation results?
\item \emph{\textbf{Singletons.}} Does Theorem~\ref{thm:graphic} extend to graphic matroids with $k\ge3$? For $k=2$, does the same conclusion hold for simple binary, regular, or paving matroids?
\item \emph{\textbf{The vertex version.}} Let $s,t$ be distinct vertices of a graph $G$, and let $X$ and $Y$ be the sets of edges incident to $s$ and $t$, respectively. If $G-s$ and $G-t$ can each be partitioned into two spanning trees, must $\chi(M(G);X,Y)\le2$? Unlike the hardness construction of Section~\ref{sec:hardness}, this question restricts $X$ and $Y$ to vertex stars.
\end{enumerate}

\medskip

\paragraph{Acknowledgments.}

The research received support from the Lend\"ulet Programme of the Hungarian Academy of Sciences (LP2021-1/2021), from the Ministry of Innovation and Technology of Hungary from the National Research, Development and Innovation Fund (ADVANCED 150556, 153096), and from the Dynasnet European Research Council Synergy project (ERC-2018-SYG 810115).
Karthekeyan was supported in part by NSF CCF-2402667.

\bibliographystyle{abbrv}
\bibliography{micc}

\appendix
\section{A binary matroid example with singleton \texorpdfstring{$X$}{X} and \texorpdfstring{$Y$}{Y}}\label{sec:binary}
In this appendix we show that the bound $k+1$ conjectured by Aharoni, Berger and Ziv cannot be improved to $k$, even when $k=2$ and $X$ and $Y$ are singletons. Let $M$ be the binary matroid on $E=\{x,p,a,b,c,d,e,f,y\}$ represented over $\mathbb F_2$ by the columns
\[
\begin{array}{c|ccccccccc}
 & x & p & a & b & c & d & e & f & y\\\hline
 & 1&1&0&0&0&1&1&1&1\\
 & 0&0&1&0&0&0&1&1&1\\
 & 0&0&0&1&0&1&0&1&1\\
 & 0&0&0&0&1&1&1&0&1
\end{array}
\]
and let $X=\{x\}$, $Y=\{y\}$. The following theorem shows that $M$ has the required properties.

\begin{theorem}\label{thm:binary-ce}
For the binary matroid $M$ above, $E\setminus \{x\}=\{p,a,b,c\}\sqcup\{d,e,f,y\}$ and $E\setminus \{y\}=\{x,a,b,d\}\sqcup\{p,c,e,f\}$ are partitions into two bases, but $\chi(M;\{x\},\{y\})=3$.
\end{theorem}
\begin{proof}
In the vector notation, $p=x$, $d=x+b+c$, $e=x+a+c$, $f=x+a+b$ and $y=x+a+b+c$.

Suppose $E=E_1\sqcup E_2$ is a coherent $2$-coloring. Since $|E\setminus \{x\}|=8=2\rk(M)$, both $E_1\setminus \{x\}$ and $E_2\setminus \{x\}$ are bases, so the class containing $x$ has $5$ elements and the other has $4$. The same holds for $y$, so $x$ and $y$ are in the same class, say $E_1$. Let $P=E\setminus\{x,y\}$ and $T=E_1\cap P$. Then $|T|=3$, and $T+x$, $T+y$ and $P\setminus T$ are bases.

As $p$ is parallel to $x$, $p\notin T$. As $y=a+d=b+e=c+f$, the set $T$ contains at most one element of each of the pairs $\{a,d\}$, $\{b,e\}$, $\{c,f\}$, hence exactly one. As $x=a+b+f=a+c+e=b+c+d=d+e+f$, the set $T$ is none of $\{a,b,f\}$, $\{a,c,e\}$, $\{b,c,d\}$, $\{d,e,f\}$. So $T$ is one of $\{a,b,c\}$, $\{a,e,f\}$, $\{b,d,f\}$, $\{c,d,e\}$, and $P\setminus T$ is respectively $\{p,d,e,f\}$, $\{p,b,c,d\}$, $\{p,a,c,e\}$, $\{p,a,b,f\}$. Since $p=x$, each of these is a circuit, a contradiction. Finally, $\chi\le3$ by Theorem~\ref{thm:threehalves}.
\end{proof}

We conclude with a remark on the role of the parallel pair $\{x,p\}$ in this example.

\begin{remark}
The example contains the parallel pair $\{x,p\}$. A computer search found no counterexample among simple binary matroids of rank $4$ with at most $8$ elements (all independent $X,Y$), simple binary matroids of rank $4$ with $9$ elements and singletons $X,Y$, and binary matroids of rank $3$ with at most $9$ elements (all independent $X,Y$).
\end{remark}

\end{document}